\documentclass[12pt,a4paper]{amsart}
\usepackage[utf8]{inputenc}%
\usepackage[T1]{fontenc}%
\usepackage[english]{babel}%
\usepackage[margin=2cm]{geometry}%
\usepackage{dsfont}%
\usepackage[pdftex]{graphicx}%
\usepackage{amsmath,amssymb,amsthm}%
\usepackage{color}%
\usepackage{float}%
\usepackage{ifthen}%
\usepackage{hyperref}%
\usepackage{tikz}%
\usepackage{pgfplots}%
\usepackage{mathtools}%
\usepackage{booktabs}%
\usepackage{pdfpages}%
\usepackage[onehalfspacing]{setspace}%
\usepackage{amssymb,amsmath,amsfonts}%
\usepackage{amsthm}%
\usepackage{doi}%
\usepackage{algorithm}%
\usepackage[
    backend=biber,
    doi=true,
    url=false,
    isbn=false,
    giveninits=true
]{biblatex}

\usepackage{algpseudocode}
\algrenewcommand\algorithmicrequire{\textbf{Input:}}
\algrenewcommand\algorithmicensure{\textbf{Output:}}
\usepackage{hyperref}
\hypersetup{
    hidelinks,
    plainpages=false
}
\usepackage{microtype}
\usepackage{tcolorbox}
\usepackage{enumitem}
\usepackage{longtable}
\usepackage{csquotes}%
\usepackage[labelformat=simple]{subcaption}

\pgfplotsset{compat=newest}
\usepgfplotslibrary{external}
\usepackage{mathtools}
\usepgfplotslibrary{colormaps}
\usepgfplotslibrary{groupplots}
\usetikzlibrary{pgfplots.groupplots}
\usepackage{multirow}
\usetikzlibrary{decorations.markings}
\pgfplotsset{compat=1.18}

\definecolor{ashgrey}{rgb}{0.7, 0.75, 0.71}%
\definecolor{brightcerulean}{rgb}{0.11, 0.67, 0.84}
\definecolor{cardinal}{rgb}{0.77, 0.12, 0.23}
\definecolor{carrotorange}{rgb}{0.93, 0.57, 0.13}%
\definecolor{kellygreen}{rgb}{0.3, 0.73, 0.09}%
\definecolor{tablegray}{gray}{0.95}
\definecolor{forestgreen}{rgb}{0.13, 0.55, 0.13}

\def\eff{\mathrm{eff}}
\def\ex{\mathrm{ex}}
\def\ext{\mathrm{ext}}

\def\s{\mathrm{s}}

\def\and{\mathrm{and~}}
\def\deal{\texttt{deal.II}}
\def\trp{\top}

\newcommand{\BDF}[1]{\textnormal{BDF}\ensuremath{(#1)}}

\newcommand{\BDFott}{\BDF{1:2}}

\newcommand{\noopsort}[1]{}

\def\qq{\qquad}

\DeclareMathOperator{\spann}{span}

\newcommand{\R}{\mathbb{R}}

\renewcommand{\S}{\mathbb{S}}

\newcommand{\norm}[1]{\lVert #1 \rVert}

\newcommand{\dual}[1]{\langle #1 \rangle}

\def\bmat#1{\left[\begin{smallmatrix}#1\end{smallmatrix}\right]}%

\def\grad{\boldsymbol{\nabla}}%
\newcommand{\jump}[1]{ [\![#1]\!]_E}

\newcommand{\Lproj}[1]{\ensuremath{\Pi_0^{#1}}}
\newcommand{\bLproj}[1]{\ensuremath{\bPi_0^{#1}}}

\def\ee{\mathrm{e}}%
\def\ptl{\partial}%
\def\tol{\mathrm{TOL}}

\def\ini{\textrm{ini}}
\def\tols{\tol_{\mathrm{s}}}
\def\tolt{\tol_{\mathrm{t}}}

\newcommand{\err}{\text{err}}%
\newcommand{\LTE}[1]{\bT^{n, (#1)}}%

\renewcommand{\bar}{\overline}
\renewcommand{\hat}{\widehat}
\renewcommand{\tilde}{\widetilde}

\theoremstyle{plain}%
\newtheorem{theorem}{Theorem}

\newtheorem{Remark}[theorem]{Remark}

\numberwithin{equation}{section}
\numberwithin{table}{section}
\numberwithin{figure}{section}

\def\EE{{\mathcal E}}

\def\MM{{\mathcal M}}
\def\NN{{\mathcal N}}
\def\OO{{\mathcal O}}

\def\RR{{\mathcal R}}
\def\SS{{\mathcal S}}

\def\TT{{\mathcal T}}

\def\bff{\boldsymbol{f}}%
\def\bg{\boldsymbol{g}}%
\def\bH{\boldsymbol{H}}%
\def\bh{\boldsymbol{h}}%
\def\bI{\boldsymbol{I}}%
\def\bL{\boldsymbol{L}}%
\def\bm{\boldsymbol{m}}%
\def\bN{\boldsymbol{N}}%
\def\bn{\boldsymbol{n}}%
\def\bP{\boldsymbol{P}}%
\def\bT{\boldsymbol{T}}%
\def\bV{\boldsymbol{V}}%
\def\bv{\boldsymbol{v}}%
\def\bw{\boldsymbol{w}}%
\def\bx{\boldsymbol{x}}%
\def\bz{\boldsymbol{z}}%
\def\bphi{\boldsymbol{\varphi}}%
\def\bPi{\boldsymbol{\Pi}}%
\def\bzero{\boldsymbol{0}}%
\def\b0{\boldsymbol{0}}%

\def\Hsym{H}
\def\bHsym{\bH}

\def\Lsym{L}
\def\bLsym{\bL}

\def\bTsym{\bT}

\newcommand{\bLspace}{\bLsym^{2}(\Omega)}
\newcommand{\Hspace}{\Hsym^1(\Omega)}
\newcommand{\bHspace}{\bHsym^1(\Omega)}

\newcommand{\Linf}{\Lsym^{\infty}}

\newcommand{\FEMspacep}[1]{\SS_h^{#1}}

\def\constcell{c_{\TT, p}}
\def\constface{c_{\Sigma, p}}
\newcommand{\cellest}[1]{\eta_{#1}(\bm_h^n, \TT_h^n)}
\newcommand{\faceest}[1]{\eta_{#1}(\bm_h^n, \Sigma_h^n)}

\definecolor{kit-green}{RGB}{0, 150, 130}
\definecolor{kit-green100}{RGB}{0, 150, 130}
\definecolor{kit-green90}{rgb}{0.1, 0.6294, 0.5588}
\definecolor{kit-green80}{rgb}{0.2, 0.6706, 0.6078}
\definecolor{kit-green75}{rgb}{0.25, 0.6912, 0.6324}
\definecolor{kit-green70}{rgb}{0.3, 0.7118, 0.6569}
\definecolor{kit-green60}{rgb}{0.4, 0.7529, 0.7059}
\definecolor{kit-green50}{rgb}{0.5, 0.7941, 0.7549}
\definecolor{kit-green40}{rgb}{0.6, 0.8353, 0.8039}
\definecolor{kit-green30}{rgb}{0.7, 0.8765, 0.8529}
\definecolor{kit-green25}{rgb}{0.75, 0.8971, 0.8775}
\definecolor{kit-green20}{rgb}{0.8, 0.9176, 0.902}
\definecolor{kit-green15}{rgb}{0.85, 0.9382, 0.9265}
\definecolor{kit-green10}{rgb}{0.9, 0.9588, 0.951}
\definecolor{kit-green5}{rgb}{0.95, 0.9794, 0.9755}

\definecolor{kit-blue}{RGB}{70, 100, 170}
\definecolor{kit-blue100}{RGB}{70, 100, 170}
\definecolor{kit-blue90}{rgb}{0.3471, 0.4529, 0.7}
\definecolor{kit-blue80}{rgb}{0.4196, 0.5137, 0.7333}
\definecolor{kit-blue75}{rgb}{0.4559, 0.5441, 0.75}
\definecolor{kit-blue70}{rgb}{0.4922, 0.5745, 0.7667}
\definecolor{kit-blue60}{rgb}{0.5647, 0.6353, 0.8}
\definecolor{kit-blue50}{rgb}{0.6373, 0.6961, 0.8333}
\definecolor{kit-blue40}{rgb}{0.7098, 0.7569, 0.8667}
\definecolor{kit-blue30}{rgb}{0.7824, 0.8176, 0.9}
\definecolor{kit-blue25}{rgb}{0.8186, 0.848, 0.9167}
\definecolor{kit-blue20}{rgb}{0.8549, 0.8784, 0.9333}
\definecolor{kit-blue15}{rgb}{0.8912, 0.9088, 0.95}
\definecolor{kit-blue10}{rgb}{0.9275, 0.9392, 0.9667}
\definecolor{kit-blue5}{rgb}{0.9637, 0.9696, 0.9833}

\definecolor{kit-red}{RGB}{162, 34, 35}
\definecolor{kit-red100}{RGB}{162, 34, 35}
\definecolor{kit-red90}{rgb}{0.6718, 0.22, 0.2235}
\definecolor{kit-red80}{rgb}{0.7082, 0.3067, 0.3098}
\definecolor{kit-red75}{rgb}{0.7265, 0.35, 0.3529}
\definecolor{kit-red70}{rgb}{0.7447, 0.3933, 0.3961}
\definecolor{kit-red60}{rgb}{0.7812, 0.48, 0.4824}
\definecolor{kit-red50}{rgb}{0.8176, 0.5667, 0.5686}
\definecolor{kit-red40}{rgb}{0.8541, 0.6533, 0.6549}
\definecolor{kit-red30}{rgb}{0.8906, 0.74, 0.7412}
\definecolor{kit-red25}{rgb}{0.9088, 0.7833, 0.7843}
\definecolor{kit-red20}{rgb}{0.9271, 0.8267, 0.8275}
\definecolor{kit-red15}{rgb}{0.9453, 0.87, 0.8706}
\definecolor{kit-red10}{rgb}{0.9635, 0.9133, 0.9137}
\definecolor{kit-red5}{rgb}{0.9818, 0.9567, 0.9569}

\definecolor{kit-yellow}{RGB}{252, 229, 0}
\definecolor{kit-yellow100}{RGB}{252, 229, 0}
\definecolor{kit-yellow90}{rgb}{0.9894, 0.9082, 0.1}
\definecolor{kit-yellow80}{rgb}{0.9906, 0.9184, 0.2}
\definecolor{kit-yellow75}{rgb}{0.9912, 0.9235, 0.25}
\definecolor{kit-yellow70}{rgb}{0.9918, 0.9286, 0.3}
\definecolor{kit-yellow60}{rgb}{0.9929, 0.9388, 0.4}
\definecolor{kit-yellow50}{rgb}{0.9941, 0.949, 0.5}
\definecolor{kit-yellow40}{rgb}{0.9953, 0.9592, 0.6}
\definecolor{kit-yellow30}{rgb}{0.9965, 0.9694, 0.7}
\definecolor{kit-yellow25}{rgb}{0.9971, 0.9745, 0.75}
\definecolor{kit-yellow20}{rgb}{0.9976, 0.9796, 0.8}
\definecolor{kit-yellow15}{rgb}{0.9982, 0.9847, 0.85}
\definecolor{kit-yellow10}{rgb}{0.9988, 0.9898, 0.9}
\definecolor{kit-yellow5}{rgb}{0.9994, 0.9949, 0.95}

\definecolor{kit-orange}{RGB}{223, 155, 27}
\definecolor{kit-orange100}{RGB}{223, 155, 27}
\definecolor{kit-orange90}{rgb}{0.8871, 0.6471, 0.1953}
\definecolor{kit-orange80}{rgb}{0.8996, 0.6863, 0.2847}
\definecolor{kit-orange75}{rgb}{0.9059, 0.7059, 0.3294}
\definecolor{kit-orange70}{rgb}{0.9122, 0.7255, 0.3741}
\definecolor{kit-orange60}{rgb}{0.9247, 0.7647, 0.4635}
\definecolor{kit-orange50}{rgb}{0.9373, 0.8039, 0.5529}
\definecolor{kit-orange40}{rgb}{0.9498, 0.8431, 0.6424}
\definecolor{kit-orange30}{rgb}{0.9624, 0.8824, 0.7318}
\definecolor{kit-orange25}{rgb}{0.9686, 0.902, 0.7765}
\definecolor{kit-orange20}{rgb}{0.9749, 0.9216, 0.8212}
\definecolor{kit-orange15}{rgb}{0.9812, 0.9412, 0.8659}
\definecolor{kit-orange10}{rgb}{0.9875, 0.9608, 0.9106}
\definecolor{kit-orange5}{rgb}{0.9937, 0.9804, 0.9553}

\definecolor{kit-lightgreen}{RGB}{140, 182, 60}
\definecolor{kit-lightgreen100}{RGB}{140, 182, 60}
\definecolor{kit-lightgreen90}{rgb}{0.5941, 0.7424, 0.3118}
\definecolor{kit-lightgreen80}{rgb}{0.6392, 0.771, 0.3882}
\definecolor{kit-lightgreen75}{rgb}{0.6618, 0.7853, 0.4265}
\definecolor{kit-lightgreen70}{rgb}{0.6843, 0.7996, 0.4647}
\definecolor{kit-lightgreen60}{rgb}{0.7294, 0.8282, 0.5412}
\definecolor{kit-lightgreen50}{rgb}{0.7745, 0.8569, 0.6176}
\definecolor{kit-lightgreen40}{rgb}{0.8196, 0.8855, 0.6941}
\definecolor{kit-lightgreen30}{rgb}{0.8647, 0.9141, 0.7706}
\definecolor{kit-lightgreen25}{rgb}{0.8873, 0.9284, 0.8088}
\definecolor{kit-lightgreen20}{rgb}{0.9098, 0.9427, 0.8471}
\definecolor{kit-lightgreen15}{rgb}{0.9324, 0.9571, 0.8853}
\definecolor{kit-lightgreen10}{rgb}{0.9549, 0.9714, 0.9235}
\definecolor{kit-lightgreen5}{rgb}{0.9775, 0.9857, 0.9618}

\definecolor{kit-purple}{RGB}{163, 16, 124}
\definecolor{kit-purple100}{RGB}{163, 16, 124}
\definecolor{kit-purple90}{rgb}{0.6753, 0.1565, 0.5376}
\definecolor{kit-purple80}{rgb}{0.7114, 0.2502, 0.589}
\definecolor{kit-purple75}{rgb}{0.7294, 0.2971, 0.6147}
\definecolor{kit-purple70}{rgb}{0.7475, 0.3439, 0.6404}
\definecolor{kit-purple60}{rgb}{0.7835, 0.4376, 0.6918}
\definecolor{kit-purple50}{rgb}{0.8196, 0.5314, 0.7431}
\definecolor{kit-purple40}{rgb}{0.8557, 0.6251, 0.7945}
\definecolor{kit-purple30}{rgb}{0.8918, 0.7188, 0.8459}
\definecolor{kit-purple25}{rgb}{0.9098, 0.7657, 0.8716}
\definecolor{kit-purple20}{rgb}{0.9278, 0.8125, 0.8973}
\definecolor{kit-purple15}{rgb}{0.9459, 0.8594, 0.9229}
\definecolor{kit-purple10}{rgb}{0.9639, 0.9063, 0.9486}
\definecolor{kit-purple5}{rgb}{0.982, 0.9531, 0.9743}

\definecolor{kit-brown}{RGB}{167, 130, 46}
\definecolor{kit-brown100}{RGB}{167, 130, 46}
\definecolor{kit-brown90}{rgb}{0.6894, 0.5588, 0.2624}
\definecolor{kit-brown80}{rgb}{0.7239, 0.6078, 0.3443}
\definecolor{kit-brown75}{rgb}{0.7412, 0.6324, 0.3853}
\definecolor{kit-brown70}{rgb}{0.7584, 0.6569, 0.4263}
\definecolor{kit-brown60}{rgb}{0.7929, 0.7059, 0.5082}
\definecolor{kit-brown50}{rgb}{0.8275, 0.7549, 0.5902}
\definecolor{kit-brown40}{rgb}{0.862, 0.8039, 0.6722}
\definecolor{kit-brown30}{rgb}{0.8965, 0.8529, 0.7541}
\definecolor{kit-brown25}{rgb}{0.9137, 0.8775, 0.7951}
\definecolor{kit-brown20}{rgb}{0.931, 0.902, 0.8361}
\definecolor{kit-brown15}{rgb}{0.9482, 0.9265, 0.8771}
\definecolor{kit-brown10}{rgb}{0.9655, 0.951, 0.918}
\definecolor{kit-brown5}{rgb}{0.9827, 0.9755, 0.959}

\definecolor{kit-cyan}{RGB}{35, 161, 224}
\definecolor{kit-cyan100}{RGB}{35, 161, 224}
\definecolor{kit-cyan90}{rgb}{0.2235, 0.6682, 0.8906}
\definecolor{kit-cyan80}{rgb}{0.3098, 0.7051, 0.9027}
\definecolor{kit-cyan75}{rgb}{0.3529, 0.7235, 0.9088}
\definecolor{kit-cyan70}{rgb}{0.3961, 0.742, 0.9149}
\definecolor{kit-cyan60}{rgb}{0.4824, 0.7788, 0.9271}
\definecolor{kit-cyan50}{rgb}{0.5686, 0.8157, 0.9392}
\definecolor{kit-cyan40}{rgb}{0.6549, 0.8525, 0.9514}
\definecolor{kit-cyan30}{rgb}{0.7412, 0.8894, 0.9635}
\definecolor{kit-cyan25}{rgb}{0.7843, 0.9078, 0.9696}
\definecolor{kit-cyan20}{rgb}{0.8275, 0.9263, 0.9757}
\definecolor{kit-cyan15}{rgb}{0.8706, 0.9447, 0.9818}
\definecolor{kit-cyan10}{rgb}{0.9137, 0.9631, 0.9878}
\definecolor{kit-cyan5}{rgb}{0.9569, 0.9816, 0.9939}

\definecolor{kit-gray}{RGB}{0, 0, 0}
\definecolor{kit-gray100}{RGB}{0, 0, 0}
\definecolor{kit-gray90}{rgb}{0.1, 0.1, 0.1}
\definecolor{kit-gray80}{rgb}{0.2, 0.2, 0.2}
\definecolor{kit-gray75}{rgb}{0.25, 0.25, 0.25}
\definecolor{kit-gray70}{rgb}{0.3, 0.3, 0.3}
\definecolor{kit-gray60}{rgb}{0.4, 0.4, 0.4}
\definecolor{kit-gray50}{rgb}{0.5, 0.5, 0.5}
\definecolor{kit-gray40}{rgb}{0.6, 0.6, 0.6}
\definecolor{kit-gray30}{rgb}{0.7, 0.7, 0.7}
\definecolor{kit-gray25}{rgb}{0.75, 0.75, 0.75}
\definecolor{kit-gray20}{rgb}{0.8, 0.8, 0.8}
\definecolor{kit-gray15}{rgb}{0.85, 0.85, 0.85}
\definecolor{kit-gray10}{rgb}{0.9, 0.9, 0.9}
\definecolor{kit-gray5}{rgb}{0.95, 0.95, 0.95}

\newcommand{\alignedintertext}[1]{%
  \noalign{%
    \vskip\belowdisplayshortskip
    \vtop{\hsize=\linewidth#1\par
    \expandafter}%
    \expandafter\prevdepth\the\prevdepth
  }%
}

\title{Residual-based adaptivity for the Landau--Lifshitz--Gilbert equation}

\author{Willy Dörfler}
\address{Institute for Applied and Numerical Mathematics, Karlsruhe Institute of Technology, Englerstr.~2, 76131 Karlsruhe, Germany}
\email{willy.doerfler@kit.edu}

\author{Stefan Karch}
\address{Institute of Analysis and Scientific Computing, TU Wien, Wiedner Hauptstr.~8--10, 1040 Wien, Austria}
\email{stefan.karch@asc.tuwien.ac.at}


\begin{document}
\clearpage

\begin{abstract}
    We propose a reliable space and time adaptive tangent plane finite element scheme for the Landau--Lifshitz--Gilbert equation, combining variable-order, variable step-size backward differentiation formulas in time with residual-based mesh refinement and coarsening in space.
    Numerical experiments confirm that the fully adaptive algorithm outperforms uniform simulations.
    In particular, we revisit an example for which finite-time blow-up of the magnetization gradient has repeatedly been observed in numerical simulations.
    In contrast, our fully adaptive simulations avoid the discrete finite-time singularity for the same initial data.
    This suggests that the often observed discrete blow-up may be an artifact of insufficient resolution.
\end{abstract}
\maketitle

\section{Introduction}
The Landau--Lifshitz--Gilbert (LLG) equation is the fundamental model to describe the dynamics of the magnetization in ferromagnetic materials.
In particular, the equation inherits a unit-length constraint, which enforces the magnetization to take values on the sphere $\SS^2$.
In applications, solutions of the LLG equation exhibit spatially localized structures, such as domain walls, vortices, or skyrmions, as well as rapid transitions in time, for instance during magnetization switching.
Resolving these structures with uniform discretizations is computationally expensive, which suggests applying space and time adaptivity for the LLG equation.

Numerical methods for the LLG equation have been studied extensively.
For an overview, we refer to the review \cite{Cimrak:2008}.
A standard approach is the tangent plane scheme (TPS) \cite{AlougesJaisson:2006, Alouges:2008}, where the discrete time derivative is computed in a discrete tangent space that accounts for the unit-length constraint.
The TPS has been extended to higher order in time \cite{AlougesET:2014, DiFrattaET:2020} and to projection-free variants \cite{Bartels:2016, AkrivisET:2026, AkrivisET:2026_Gauss, AldeET:2026}, in which the unit-length constraint is satisfied only approximately.
Optimal-order a~priori error estimates were derived in \cite{AFKL:2021} for linearly implicit backward differentiation formula (BDF) methods of orders up to $5$ combined with finite elements of arbitrary polynomial degree, where the unit-length constraint is satisfied in a weak $L^2$ sense.

Adaptive strategies are widely used in computational micromagnetics \cite{Bagneres-ViallixET:1991, TakoET:1997, ScholzET:1999, HertelKronmuller:1998, GarciaRoma:2006, Goldenits:2012, Shepherd:2015, ExlET:2017, FangWang:2024, AkrivisET:2026}, but their mathematical justification is largely missing.
Notably, an a~posteriori error estimate for the TPS was derived in the preceding work \cite{Karch:2026_2} for BDF(2) in time and finite elements of arbitrary polynomial degree in space.
There, however, the estimators were not yet used to drive an adaptive algorithm.

In this work, we build on \cite{AFKL:2021, Karch:2026_2} and construct a fully adaptive algorithm for the TPS.
Precisely, we combine residual-based spatial error estimators \cite{Verfuerth:2013} with an adaptive control of the time-step sizes and the BDF order.
For the temporal part, we exploit that we compute a predictor based on extrapolation for the TPS in each step and illustrate that the difference between the computed and the predicted value is closely related to the local truncation error (LTE) of the BDF method.
This adapts the classical error estimation of ODE solvers \cite{CelayaET:2014, ShampineReichelt:1997} to the structure of the TPS.
We demonstrate in numerical experiments that the estimators converge with the expected order, are reliable, and that the fully adaptive algorithm outperforms uniform refinement.
In particular, we apply the algorithm to a numerical example introduced in \cite{BartelsKoProhl:2008}, for which singular behavior on uniform meshes has been observed in the literature \cite{BartelsKoProhl:2008, AldeET:2026, AnGaoSun:2021, GongET:2026, ChengShen:2023}.
In contrast, we observe that no blow-up occurs under adaptive refinement.
This suggests that the blow-up observed on uniform meshes is a discretization artifact rather than a property of the exact solution.

The remainder of this paper is organized as follows.
In Section~\ref{SEC:cont-llg}, we introduce the LLG equation and its TPS formulation.
Section~\ref{SEC:discr-llg} presents the fully discrete TPS.
In Section~\ref{SEC:apost}, we derive the a~posteriori error estimators.
Based on these estimators, we formulate the fully adaptive algorithm and present the numerical experiments in Section~\ref{SEC:numerics}.

\section{Continuous problem}\label{SEC:cont-llg}
\subsection{Notation}
Let $\Omega \subset \R^d$, $d=2,3$, be a bounded Lipschitz domain.
We consider the standard Sobolev spaces $V \coloneqq \Hspace$, and the Lebesgue spaces $L^2(\Omega)$,~see~\cite{AdamsET:2003}.
Bold symbols denote vector-valued quantities and the corresponding spaces.

For $n \ge 0$, let $V_h^n \coloneqq \FEMspacep{p}(\TT_h^n) \subset V$ denote the conforming finite element space of polynomial degree $p \ge 1$ on a shape-regular triangulation $\TT_h^n$ of the domain $\Omega$ at time $t_n$ and $\Sigma_h^n$ the set of all edges ($d=2$) or faces ($d=3$) of $\TT_h^n$,~cf.~\cite{ErnGuermond:2021I}.
Furthermore, we denote by $\Lproj{n}:L^2(\Omega) \to V_h^n$ the $L^2$-orthogonal projection.
For $\bw \in \bV\setminus\{\boldsymbol{0}\}$, we define the normalization by
\begin{align*}
    \bN(\bw) = \frac{\bw}{|\bw|}.
\end{align*}
The discrete Laplacian $- \Delta_h^n : \bH^1(\Omega) \to \bV_h^n$ is defined for $\bw \in \bHspace$ by
\begin{align*}
    \dual{- \Delta_h^n \bw, \bphi_h^n}
    = \dual{\grad \bw, \grad \bphi_h^n}
     - \dual{\bg, \gamma_D \bphi_h^n}
\end{align*}
for all $\bphi_h^n \in \bV_h^n$, where $\gamma_D$ denotes the Dirichlet trace operator and $\bg$ the Neumann boundary condition prescribed on $\ptl\Omega$,~cf.~\cite[Thm.~3.37;~(4.14)]{McLean:2000}.
For the homogeneous Neumann boundary conditions considered in this work, $\bg=\bzero$.
The interior cell residual and the jump residual across the element interfaces for $\bw_h^n \in \bV_h^n$ are given by
\begin{align*}
    R_K(\bw_h^n) \coloneqq (\Delta - \Delta_h^n)\bw_h^n
\end{align*}
for $K \in \TT_h^n$ and
\begin{align*}
    R_E(\bw_h^n) \coloneqq
    \begin{cases}
    \jump{\ptl_{\bn} \bw_h^n}, & \text{for } E
       \in \Sigma_h^n \cap \Omega, \\
    \ptl_{\bn} \bw_h^n, & \text{for } E \in \Sigma_h^n \cap \ptl \Omega.
    \end{cases}
\end{align*}
We denote by $h_K$ the diameter of an element $K\in\TT_h^n$ and by $h_E$ the diameter of a face $E\in\Sigma_h^n$.
These are the residuals of standard elliptic residual-based a~posteriori error estimators \cite{Verfuerth:2013}.

\subsection{LLG equation}
Historically, the Landau--Lifshitz equation \cite{LandauLifshitz:1935} is given by
\begin{align}\label{EQ:LL-eq}
    \ptl_t \bm
    = - \frac{1}{1 + \alpha^2} \bm \times \bh_\eff(\bm)
      - \frac{\alpha}{1 + \alpha^2} \bm
      \times (\bm \times \bh_\eff(\bm))
\end{align}
for some $\alpha>0$, which is mathematically equivalent to the Gilbert formulation \cite{Gilbert:2004}
\begin{align*}
    \ptl_t \bm - \alpha \bm \times \ptl_t \bm
    = - \bm \times \bh_\eff(\bm).
\end{align*}
The effective field, defined as the negative functional derivative of the micromagnetic energy, we consider in this work is given by
\begin{align*}
    \bh_\eff(\bm)
    &= \ell_\ex^2 \Delta \bm + \bh_\ext,
\end{align*}
where $\ell_\ex >0$ denotes the exchange length and $\bh_\ext$ an external field.
Equivalently, taking $\alpha$ times \eqref{EQ:LL-eq}, adding $\bm \times$ \eqref{EQ:LL-eq} and using vector identities, as well as $|\bm|=1$ and $\bm \cdot \ptl_t \bm = 0$, we obtain the alternative LLG equation
\begin{equation}\label{EQ:LLG-eq}
\begin{aligned}
    \alpha \ptl_t \bm + \bm \times \ptl_t \bm
    &= \bP(\bm) \bh_\eff(\bm),
    \\
    \bm \cdot \ptl_t \bm  &= 0,
\end{aligned}
\end{equation}
where $\bP(\bm) = \bI - \bm \bm^\trp$ denotes the orthogonal projection onto the tangent plane to the unit sphere $\S^2$ at $\bm$.
\eqref{EQ:LLG-eq} is supplemented with an initial condition $\bm(0) = \bm^0$ satisfying $|\bm^0| = 1$ a.e.\ in $\Omega$ and homogeneous Neumann boundary conditions.
The following considerations are based on the formulation \eqref{EQ:LLG-eq}.

In applications, the effective field may contain further contributions, such as anisotropy, the stray field, or the Dzyaloshinskii--Moriya interaction (DMI) \cite{HrkacET:2019, PraetoriusET:2022}.
These terms are of lower order than the exchange contribution.
Since anisotropy and DMI are linear and local, they can be treated either implicitly or explicitly in time integration schemes, whereas the non-local stray field is usually included explicitly \cite{PraetoriusET:2014, DiFrattaET:2020}.

\subsection{Weak formulation}
To derive the weak formulation for \eqref{EQ:LLG-eq}, we first define the tangent space
\begin{align*}
    \bTsym(\bm) = \{ \bphi \in \bV\,:\, \bm \cdot \bphi
    = 0~\textrm{a.e.}\} = \{ \bphi \in \bV\,:\, \bP(\bm) \bphi
    = \bphi\},
\end{align*}
and then the problem:
Find $\bm \in \Lsym^2(0, T; \bV)$ with $\ptl_t \bm \in \Lsym^2(0, T; \bTsym(\bm))$ such that
\begin{align}
	\label{EQ: linearized LLG analytical}
	\alpha \dual{\ptl_t \bm, \bphi}
      + \dual{\bm \times \ptl_t \bm, \bphi}
      + \ell_\ex^2 \dual{\grad \bm, \grad \bphi}
    = \dual{\bh_\ext, \bphi}, \qq \forall \bphi
      \in \Lsym^2(0, T; \bTsym(\bm)).
\end{align}
The existence of global weak solutions of the LLG equation was established in \cite{Visintin:1985, AlougesET:1992}.
However, in general, weak solutions are not unique \cite{AlougesET:1992}.
If a strong solution exists, it coincides with the weak solutions \cite{DiFrattaET:2020_2}, and the existence of non-trivial regular solutions is given in \cite{FeischlTran:2017}.

\section{Discretization}\label{SEC:discr-llg}
\subsection{Time discretization}

We consider a non-uniform partition $0 = t_0 < t_1 < \dots < t_N = T$ with local time-step sizes $\tau_n := t_n - t_{n-1}$ for $n = 1, \dots, N$.
Let $\bm^n \in\bV$ denote the numerical approximation of the magnetization vector at the time $t_n$.
First, we define the backward divided differences recursively for $j \ge 1$ by
\begin{align}
    \bm[t_n,\ldots,t_{n-j}]
    \coloneqq
    \nabla^j \bm^n
    \coloneqq
    \frac{\nabla^{j-1}\bm^n-\nabla^{j-1}\bm^{n-1}}{t_n-t_{n-j}},
    \qq
    \nabla^0 \bm^n \coloneqq \bm^n.
\end{align}
The corresponding Newton interpolation polynomial $\bP$ for the history $\bm^{n}, \ldots, \bm^{n-j}$ is given by
\begin{align}
    \bP[\bm^{n}, \ldots, \bm^{n-j}](t)
    :=
    \sum_{\ell=0}^{j}
    \nabla^\ell \bm^{n}
    \prod_{i=0}^{\text{$\ell-1$}}(t-t_{n-i}) \in \mathbb{P}^j,
\end{align}
where an empty product evaluates to $1$.
Using the interpolation polynomial, the variable-step size \BDF{k} approximation of the time derivative at $t_n$ is given by
\begin{align}
    \label{EQ:def-bdf}
    \bv^{n, (k)} \coloneqq \ptl_t \bP[\bm^{n}, \ldots, \bm^{n-k}](t_n).
\end{align}
Since $\bP[\bm^{n}, \ldots, \bm^{n-k}]$ is affine-linear in $\bm^{n}, \ldots, \bm^{n-k}$, there exists a scalar $\beta^{n, (k)}$, depending only on $\tau_n, \ldots, \tau_{n-k+1}$, and a history term $\bm_{\mathrm{hist}}^{n, (k)} \in \spann \{\bm^{n-1},\ldots,\bm^{n-k}\}$, such that
\begin{align}
    \label{EQ:v-affine-m}
    \bv^{n,(k)} = \beta^{n, (k)} \bm^n - \bm_{\mathrm{hist}}^{n,(k)}.
\end{align}
In particular, for $k = 1, 2$, we obtain
\begin{align*}
    \bv^{n, (1)} = \frac{\bm^n - \bm^{n-1}}{\tau_n}, \qq
    \bv^{n, (2)} = \frac{1}{\tau_n}
    \Big(\frac{1 + 2\kappa_n}{1 + \kappa_n} \bm^n
      - (1 + \kappa_n) \bm^{n-1}
      + \frac{\kappa_n^2}{1 + \kappa_n} \bm^{n-2}\Big),
\end{align*}
where $\kappa_n = \tau_n / \tau_{n-1}$ denotes the consecutive time-step ratio.
To effectively decouple the implicit nonlinearities in the LLG equation, we introduce the predictor
\begin{align}
    \label{EQ:predictor-def}
    \hat \bm^{n, (k)}
    \coloneqq
    \bP[\bm^{n-1},\ldots,\bm^{n-k-1}](t_n)
\end{align}
for $n \ge k+1$. If $n = k$, we employ the predictor $\hat \bm^{n, (k-1)}$.
Optionally, we normalize the predictor by $\bN$.
With these definitions at hand, the semi-discrete \BDF{k} discretization of the LLG equation \eqref{EQ: linearized LLG analytical} is given by:
Find $\bm^n$ with $\bv^{n, (k)} \in \bTsym(\hat \bm^{n, (k)})$ such that
\begin{align*}
	{\alpha} \dual{\bv^{n, (k)}, \bphi}
      + \dual{\hat \bm^{n, (k)} \times \bv^{n, (k)}, \bphi}
      + \ell_\ex^2 \dual{\grad \bm^n, \grad \bphi}
    = \dual{\bh_\ext(t_n), \bphi}, \qq
      \forall \bphi \in \bTsym(\hat \bm^{n, (k)}).
\end{align*}

\subsection{Full discretization}
We consider for $\bm \in \bH^1(\Omega)$ the discrete tangent space as in \cite{AFKL:2021}, which satisfies the normalization constraint in a weak $L^2$-sense, namely
\begin{align}
    \label{EQ:weak-l2-tp}
    \bT_h^n(\bm) = \big\{\bphi_h^n \in \bV_h^n \,:\,
      \dual{\bm \cdot \bphi_h^n, \psi_h^n} = 0
      \textrm{ for all } \psi_h^n \in V_h^n\big\}.
\end{align}
Let $\bm_h^0 := \bLproj{0} \bm(0)$.
In summary, for $n \ge k$, we consider for \eqref{EQ: linearized LLG analytical} the fully discrete scheme:
Find $\bm_h^n$ with $\bv_h^{n, (k)} \in \bTsym_h^n(\hat \bm_h^{n, (k)})$ such that
\begin{align}
	\label{EQ: discrete LLG}
	{\alpha} \dual{\bv_h^{n, (k)}, \bphi_h^n}
    + \dual{\hat \bm_h^{n, (k)} \times \bv_h^{n, (k)} , \bphi_h^n}
    + \ell_\ex^2 \dual{\grad \bm_h^n, \grad \bphi_h^n}
    = \dual{\bh_{h, \ext}^n, \bphi_h^n}
\end{align}
for all $\bphi_h^n \in \bTsym_h^n(\hat \bm_h^{n, (k)} )$, where $\bh_{h, \ext}^n \coloneqq \bLproj{n} \bh_\ext(t_n)$.
Finally, using \eqref{EQ:v-affine-m}, we obtain for $\bv_h^{n, (k)}$ the following linear system:
Find $\bv_h^{n, (k)} \in \bTsym_h^n(\hat \bm_h^{n, (k)})$ such that
\begin{equation}\label{EQ:lin-v-discrete-LLG}
\begin{aligned}
    {\alpha} \dual{\bv_h^{n,(k)}, \bphi_h^n}
    + \dual{\hat\bm_h^{n,(k)} \times \bv_h^{n,(k)} , \bphi_h^n}
    + \frac{\ell_\ex^2}{\beta^{n, (k)}}
    &\dual{\grad\bv_h^{n,(k)}, \grad \bphi_h^n}\\
    &= \dual{\bh_{h,\ext}^n, \bphi_h^n}
    - \frac{\ell_\ex^2}{\beta^{n, (k)}}
    \dual{\grad\bm_{h,\rm hist}^{n,(k)}, \grad\bphi_h^n}
\end{aligned}
\end{equation}
for all $\bphi_h^n \in \bTsym_h^n(\hat \bm_h^{n, (k)})$.

\section{A posteriori error estimation and adaptivity}\label{SEC:apost}
\def\lte{T}
\newcommand{\estlocal}[1]{\varepsilon_n^{(#1)}}
\newcommand{\estglobal}[1]{\EE^{(#1)}}

In this section, we recall the rigorous a posteriori error bounds for the fully discrete scheme and derive the corresponding spatial and temporal adaptive algorithm.

\subsection{A~posteriori error bound}
The reliability of our adaptive framework is guaranteed by the following theorem from \cite{Karch:2026_2}, which establishes that the combined spatial and temporal estimators provide an upper bound for the actual discretization error.

\begin{theorem}[A~posteriori error estimate]
    \label{THM: main theorem}
    Let $\bm$ denote a sufficiently regular solution of \eqref{EQ: linearized LLG analytical}, and let $\bm_h^n$ be the solution of \eqref{EQ: discrete LLG} for $n \ge k$ in case of $k = 2$.
    Then
    \begin{equation}
    \begin{aligned}
        \label{EQ: a post full}
        \norm{\grad (\bm - \bm_h)}_{\Linf(t_0, t_N; \bLspace)}^2
        &\lesssim
        \max_{2 \le n \le N} \Lambda_n
        + \estglobal{2} + \RR,
    \end{aligned}
    \end{equation}
    where
    \begin{align}
       \label{EQ:apost-space-est}
       \Lambda_n
       &:= \sum\limits_{K \in \TT_h^n} h_K^2
        \norm{R_K(\bm_h^n)}_{\bLsym^2(K)}^2
        + \sum\limits_{E \in \Sigma_h^n} h_E
        \norm{R_E(\bm_h^n)}_{\bLsym^2(E)}^2
    \end{align}
    denotes the space error estimator,
    \begin{align}
        \label{EQ:apost-time-est}
        \EE^{(2)} = \sum\limits_{n=3}^N \frac{\tau_n^3}{\kappa_n^2}
        \norm{\bm_h[t_n, \dots, t_{n-2}]
        - \bm_h[t_{n-1}, \dots, t_{n-3}]}_{\bLsym^2(\Omega)}^2
    \end{align}
    the time error estimator and $\mathcal R$ collects the remaining contributions appearing in the a posteriori error estimate.
\end{theorem}

The remainder $\RR$ collects further error contributions, such as data oscillation of $\bh_\ext$ and consistency errors arising from the weak enforcement of the tangent-space constraint.
These additional terms in $\RR$ are not utilized later within the space and time adaptive Algorithm~\ref{ALG:Algo1} and are therefore omitted from the subsequent discussion.
Numerical experiments, for instance convergence with optimal rates, for the additional terms in $\RR$ are provided in \cite[Fig.~5.3.2\,and\,Fig.~5.3.5]{Karch:2026}.

\subsection{Space adaptivity}
The local refinement and coarsening procedures are driven by the residual-based space error estimator.
For a given time step $t_n$, we decompose the global space error estimator \eqref{EQ:apost-space-est} into cell and face contributions, which are given by
\begin{align}
    \label{EQ:cell-est}
    \cellest{p}
    &\coloneqq \constcell\Bigg( \sum\limits_{K \in \TT_h^n} h_K^2
     \norm{R_K(\bm_h^n)}_{\bLsym^2(K)}^2 \Bigg)^{1/2},
    \\
    \label{EQ:face-est}
    \faceest{p}
    &\coloneqq \constface\Bigg( \sum\limits_{E \in \Sigma_h^n} h_E
    \norm{R_E(\bm_h^n)}_{\bLsym^2(E)}^2 \Bigg)^{1/2},
\end{align}
where $\constcell, \constface > 0$ are some positive scaling parameters.
In practice, we combine the local (cell and face) contributions of $\cellest{p}$ and $\faceest{p}$ into an element-wise estimator
\begin{align}
    \label{EQ:local-indicator}
    \eta_{p}(\bm_h^n, K) \coloneqq \constcell\, h_K
    \norm{R_K(\bm_h^n)}_{\bLsym^2(K)}
    + \constface  \bigg( \sum\limits_{E \subset \ptl K \cap \Sigma_h^n}
    h_E \norm{R_E(\bm_h^n)}_{\bLsym^2(E)}^2 \bigg)^{1/2},
\end{align}
for $K \in \TT_h^n$.
Then, we use the bulk criterion as marking strategy for coarsening and refinement.
For a fixed parameter $\theta_\mathrm{r} \in [0, 1]$, we mark a subset $\MM_h^n \subset \TT_h^n$ of minimal cardinality for refinement such that
\begin{align}
    \label{EQ:bulk-criterion-ref}
    \theta_\mathrm{r} \sum\limits_{K \in \TT_h^n}\eta_{p}(\bm_h^n, K)^2
    \le \sum\limits_{K \in \MM_h^n} \eta_{p}(\bm_h^n, K)^2.
\end{align}
On the other hand, for coarsening we mark with fixed $\theta_\mathrm{c} \in [0, 1]$ a subset $\NN_h^n \subset \TT_h^n$ of maximal cardinality such that
\begin{align}
    \theta_\mathrm{c} \sum\limits_{K \in \TT_h^n}\eta_{p}(\bm_h^n, K)^2
    \ge \sum\limits_{K \in \NN_h^n} \eta_{p}(\bm_h^n, K)^2.
\end{align}
In this way, mesh elements with a large local residual are marked for refinement, whereas cells with small local residuals are marked for coarsening.

To ensure a balance between the cell and face residuals, we equilibrate the a~posteriori estimators using the calibrated scaling parameters detailed in Table~\ref{Table:Const-apost}.
We note that the face residual estimator $\faceest{p}$ converges with an additional order for even polynomial degrees, as demonstrated later in Section~\ref{SEC:spacedom}.
Thus, we equilibrate these with comparable constants as for the odd polynomial degrees.

\begin{table}[h]
\centering
\begin{tabular}{lcccc}
\toprule
 & $p=1$ & $p=2$ & $p=3$ & $p=4$ \\
\midrule
$\constface$ & 0.42 & 0.36 & 0.30 & 0.24 \\
$\constcell$ & 0.28 & 0.20 & 0.12 & 0.08 \\
\bottomrule
\end{tabular}
\caption{Scaling parameter choice in \eqref{EQ:local-indicator} for finite element degree $p$.}
\label{Table:Const-apost}
\end{table}

\subsection{Time adaptivity and local truncation error}
The leading term of the local truncation error (LTE) at $t_n$ for the \BDF{k} method, denoted by $\LTE{k}$, is given by
\begin{align}
    \label{EQ:LTE_general}
    \LTE{k} \coloneqq \frac{\tau_n}{(k+1)!}\prod_{j=0}^{k-1}
       \left(\sum_{i=0}^{j}\tau_{n-i}\right)\ptl_t^{k+1}\bm(t_n),
\end{align}
cf.~\cite[p.~2923]{GarciaNovo:2023}.
In the case of a uniform step size $\tau$, this expression simplifies to
\begin{align*}
    \LTE{k} = \frac{1}{k+1} \tau^{k+1} \ptl_t^{k+1} \bm(t_n).
\end{align*}
Since $\bP[\bm^n,\ldots,\bm^{n-k-1}]$ interpolates $\bm^n$ at $t_n$, we have $\bP[\bm^n,\ldots,\bm^{n-k-1}](t_n) = \bm^n$.
On the other hand, since Newton's interpolation polynomial is independent of the order in which the nodes are added, we may equivalently obtain $\bP[\bm^n,\ldots,\bm^{n-k-1}]$ by appending $t_n$ as the last node to $\bP[\bm^{n-1},\ldots,\bm^{n-k-1}]$, i.e.,
\begin{align}
    \label{EQ:reorder-interp}
    \bP[\bm^n,\ldots,\bm^{n-k-1}](t)
    = \bP[\bm^{n-1},\ldots,\bm^{n-k-1}](t)
     + \bm[t_n,\ldots,t_{n-k-1}]\;\prod_{j=1}^{k+1}(t-t_{n-j}).
\end{align}
Evaluating \eqref{EQ:reorder-interp} at $t = t_n$, and recalling the definition of the predictor \eqref{EQ:predictor-def}, we arrive at
\begin{align}
    \label{EQ:estdiff-intermediate}
    \bm^n - \hat \bm^{n,(k)}
    = \bm[t_n,\ldots,t_{n-k-1}]\;\prod_{j=1}^{k+1}(t_n - t_{n-j}).
\end{align}
Finally, using $t_n - t_{n-j} = \sum_{i=0}^{j-1}\tau_{n-i}$ for $j \ge 1$ yields for the difference between the computed and predicted solution at $t_n$
\begin{align}
    \label{EQ:estdiff-approx}
    \bm^n - \hat \bm^{n, (k)}
    = \bm[t_n,\ldots,t_{n-k-1}]
      \;\prod_{j=0}^{k}\left( \sum_{i=0}^{j}\tau_{n-i} \right) .
\end{align}
Assuming that the exact solution is sufficiently smooth in time, the divided difference satisfies
\begin{align*}
    m_\ell[t_n,\ldots,t_{n-k-1}] = \frac{\ptl_t^{k+1} m_\ell(\xi_{n, \ell})}{(k+1)!}
\end{align*}
for some intermediate value $\xi_{n, \ell}\in(t_{n-k-1},t_n)$ and each component $\ell = 1, 2, 3$.
Consequently, using $\ptl_t^{k+1 }m_\ell(\xi_{n, \ell}) \approx \ptl_t^{k+1 }m_\ell(t_n)$ we obtain
\begin{align*}
    \bm^n - \hat \bm^{n, (k)}
    \approx \frac{\ptl_t^{k+1 }\bm(t_n)}{(k+1)!} \prod_{j=0}^{k}
      \left( \sum_{i=0}^{j}\tau_{n-i} \right).
\end{align*}
Combining this with \eqref{EQ:LTE_general}, we arrive at
\begin{align*}
    \LTE{k} \approx
    h_k(\tau_n, \dots, \tau_{n-k}) \big( \bm^n - \hat \bm^{n, (k)} \big)
    \approx \frac{1}{k+1} \big( \bm^n - \hat \bm^{n, (k)} \big),
\end{align*}
where
\begin{align*}
    h_k(\tau_n,\dots,\tau_{n-k})
       \coloneqq \frac{\tau_n}{\tau_n+\tau_{n-1}+\dots+\tau_{n-k}}.
\end{align*}

\subsection{Adaptive time-step and order selection}
\label{SEC:timestepping_orderselection}

Following the approach in \cite[(9.15)]{DeuflhardWeiser:2012} and \cite{CelayaET:2014}, we equilibrate the LTE by adapting consecutive time-step sizes via
\begin{align}
    \label{EQ:tau-update}
    \tau_{n+1}^{(k)}
    = \Bigg(\frac{s_k \,\tol}{\norm{\LTE{k}}_{\bL^2(\Omega)}}\Bigg)^{\frac{1}{k+1}} \tau_n
    = \Bigg(\frac{(k+1) s_k \, \tol}{\norm{\bm^n - \hat \bm^{n, (k)}}_{\bL^2(\Omega)}}
      \Bigg)^{\frac{1}{k+1}} \tau_n
\end{align}
with the safety factors
\begin{align*}
    s_1 = 0.72, \qq s_2 = 0.6, \qq s_3 = 0.4, \qq s_4 = 0.2\,.
\end{align*}

Higher-order BDF methods are particularly attractive since, regardless of the order $k$, each time step requires (almost) the same computational cost.
Conversely, higher-order BDF methods are not A-stable, especially when using variable time steps.
Therefore, it is beneficial to adaptively select the order during computation.

The BDF order $k^\star$ for the next time-step is then determined by
\begin{align}
    \label{EQ:next-bdf-order}
    k^\star = \arg \max\limits_{k_{\min}
       \le k \le k_{\max}} \tau_{n+1}^{(k)}.
\end{align}
Now, we choose the order which maximizes the step-size, i.e.,~minimizing the LTE, however, we restrict the order change to $\pm 1$ at each step.
Once the order is changed, the new order $k^\star$ is maintained for $20$ steps before permitting another order change \cite{CelayaET:2014, GearWatanabe:1974, HayET:2015}.
In adaptive computations, BDF methods tend in case of coarsening to develop high-frequency error components that disturb the adaptive process.
Such error modes are easier to detect by the higher-order derivatives of the numerical solution \cite{HayET:2015}.
Motivated by this, we consider the following stability criterion: the \BDF{k} method is considered stable if and only if the predicted step-sizes for orders $1$ to $k+1$ are strictly increasing,~i.e.,
\begin{align}
    \label{EQ:stab-cond}
    \tau_{n+1}^{(1)} < \dots < \tau_{n+1}^{(k)} < \tau_{n+1}^{(k+1)}.
\end{align}
An order change from $k$ to $k+1$ is only permitted if the order $k+1$ satisfies the stability condition \eqref{EQ:stab-cond}.
Furthermore, if an order fails the stability condition and is therefore rejected, it enters a \emph{quarantine period} as described in \cite{HayET:2015}.

\subsection{Equivalence to the local truncation error}
We define for $k \ge 1$ the global time error estimator by
\begin{align}
    \label{EQ:estglobal-k}
    \estglobal{k}
    &\coloneqq \sum\limits_{n=k+1}^N \tau_n \estlocal{k}\\
    \intertext{with}
    \notag
    \estlocal{k}
    &\coloneqq \Big(\frac{\tau_n}{\kappa_n} \Big)^{2(k-1)}
    \norm{\bm[t_n, \dots, t_{n-k}] - \bm[t_{n-1}, \dots, t_{n-k-1}]}
     _{\bL^2(\Omega)}^2.
\end{align}
Thus, the global estimator \eqref{EQ:estglobal-k} precisely matches the time error estimator given in Theorem~\ref{THM: main theorem} for the specific case $k=2$.
We now establish the explicit relationship to the local truncation error.
By applying the recursive definition of the divided differences, we can express the difference of divided differences as a single higher-order term
\begin{align*}
    \bm[t_n, \dots, t_{n-k}] - \bm[t_{n-1}, \dots, t_{n-k-1}]
    = \Big( \sum\limits_{i=0}^k \tau_{n-i}\Big)
      \bm[t_n, \dots, t_{n-k-1}].
\end{align*}
Inserting this identity directly into the definition of $\estlocal{k}$ yields
\begin{align}
    \label{EQ:estlocal-divided-diff}
    \estlocal{k} = \Big(\frac{\tau_n}{\kappa_n} \Big)^{2(k-1)}
    \Big( \sum\limits_{i=0}^k \tau_{n-i} \Big)^2
    \norm{\bm[t_n, \dots, t_{n-k-1}]}_{\bL^2(\Omega)}^2.
\end{align}
Substituting \eqref{EQ:estdiff-approx} to relate the divided difference back to the polynomial extrapolation error gives
\begin{align*}
    \estlocal{k} = \Big(\frac{\tau_n}{\kappa_n} \Big)^{2(k-1)}
    \prod\limits_{j=0}^{k-1} \Big( \sum\limits_{i=0}^j \tau_{n-i} \Big)^{-2}
    \norm{\bm^n - \hat \bm^{n, (k)}}_{\bL^2(\Omega)}^2.
\end{align*}
Consequently, $\estlocal{k}$ is equivalent to the norm of the local truncation error up to a computable scaling factor $C_n^{(k)}$, namely,
\begin{align*}
    \estlocal{k}
    = \big(C_n^{(k)}\big)^2 \norm{\bm^n - \hat \bm^{n, (k)}}_{\bL^2(\Omega)}^2
    \quad\text{with}\quad
    C_n^{(k)} \coloneqq \Big(\frac{\tau_n}{\kappa_n} \Big)^{k-1}
    \prod\limits_{j=0}^{k-1} \Big( \sum\limits_{i=0}^j \tau_{n-i}\Big)^{-1}.
\end{align*}
In particular, for $k=2$ we obtain
\begin{align*}
    C_n^{(2)}
    = \frac{\tau_n}{\kappa_n} \frac{1}{\tau_n (\tau_n + \tau_{n-1})}
    = \frac{1}{\kappa_n (\tau_n + \tau_{n-1})}
    = \frac{1}{\tau_n (\kappa_n + 1)}.
\end{align*}

\section{Numerical experiments}\label{SEC:numerics}
We employ the following space and time adaptive algorithm.
In general, we start with \BDF{1} using a sufficiently small time-step size and successively increase the BDF order.
In case the maximal order is given by $k_{\max}\ge1$, we denote the algorithm by $\BDF{1:k_{\max}}$.

\begin{algorithm}

\caption{Space and time adaptive tangent plane scheme}
\label{ALG:Algo1}
\begin{algorithmic}[1]

\Require Initial mesh $\TT_h^{\ini}$, initial magnetization $\bm_h^0$, final time $T$, space tolerance $\tols$, time tolerance $\tolt$, finite element degree $p$.

\State Refine $\TT_h^{\ini}$ until $\eta_p(\bm_h^0, \TT_h^{\ini}) + \eta_p(\bm_h^0, \Sigma_h^{\ini}) \le \tols$ and set the resulting mesh to $\TT_h^0$.

\State Compute $\bv_h^0$ from \eqref{EQ: discrete LLG} with $\hat \bm_h^0 = \bm_h^0$.

\State Set $\tilde\tau_1=\tolt/\|\bv_h^0\|$.

\State Solve \eqref{EQ: discrete LLG} with $k=1$ for $\tilde \bv_h^{1, (1)}$ with $\hat\bm_h^1=\bN(\bm_h^0+\tilde\tau_1\bv_h^0)$.

\State Compute $\tau_1 = \big({{\frac12\,\tolt}/{\norm{(\tilde \bv_h^{1, (1)} - \bv_h^0)/\tilde \tau_1}_{\bL^2(\Omega)}}}\big)^{1/2}$.

\State Recompute the first step with $\tau_1$.

\State Set $k^\star = 1$.

\State Solve \eqref{EQ: discrete LLG} for $\bv_h^{1, (k^\star)}$ with $\hat\bm_h^1=\bN(\bm_h^0+\tau_1\bv_h^0)$.

\State Update $\bm_h^1$ by \eqref{EQ:v-affine-m}.

\For{$n=2,\ldots,N$}

    \State Compute $\hat\bm_h^{n, (k^\star)}$ by \eqref{EQ:predictor-def} and set $\hat\bm_h^{n, (k^\star)} \leftarrow \bN(\hat\bm_h^{n, (k^\star)})$.

    \State Optionally: Compute explicit terms (e.g.~stray field).

    \State Solve \eqref{EQ: discrete LLG} for $\bv_h^{n, (k^\star)}$.

    \State Update $\bm_h^n$ by \eqref{EQ:v-affine-m}.

    \State Normalize $\tilde\bm_h^n = \bN(\bm_h^n)$.
    \% For estimation only

    \State Evaluate \eqref{EQ:face-est} and \eqref{EQ:cell-est} and set $\err_\s = \eta_p(\tilde\bm_h^n, \TT_h^n) + \eta_p(\tilde\bm_h^n, \Sigma_h^n)$.

    \If{$\err_\s>\tols$}
        \State Mark for refinement.
    \EndIf

    \State Mark for coarsening.

    \State Adapt spatial mesh and transfer the solution history by \eqref{EQ:ert}.

    \State Update $k^\star$ by \eqref{EQ:next-bdf-order} and $\tau_{n+1}^{(k^\star)}$ with $\tolt$ by \eqref{EQ:tau-update}.

    \If{$t_n+\tau_{n+1}^{(k^\star)} > T$}
        \State Set $\tau_{n+1}^{(k^\star)} = T-t_n$.
    \EndIf

\EndFor

\end{algorithmic}
\end{algorithm}

\newcommand{\errgrad}{e_{\grad}}
\newcommand{\errnorm}{e_{\S}}

We implemented Algorithm~\ref{ALG:Algo1} using the finite element library \deal\ version 9.8.0 \cite{BangerthET:2026}.
To validate the algorithm, we consider the maximal gradient and normalization error given by
\begin{align}
    \label{EQ:Def_errs}
    \errgrad \coloneqq \max\limits_{n=1, \dots, N_t} \,
    \norm{\grad (\bm_h^n - \bm(t_n))}_{\bL^2(\Omega)},
    \qq
    \errnorm \coloneqq \max\limits_{n=1, \dots, N_t} \,
    \norm{ |\bm_h^n| - 1 }_{L^\infty(\Omega)},
\end{align}
where $N_t$ denotes the number of time steps.
If Algorithm~\ref{ALG:Algo1} replaces the mesh $\TT_h^n$ by $\TT_h^{n+1}$, the history $\bm_h^{n-j}$, $j=0,\dots,k_{\max}$, used in \eqref{EQ:predictor-def} and \eqref{EQ:lin-v-discrete-LLG}, is transferred to $\bV_h^{n+1}$ by the elliptic reconstruction transfer $\bPi^{n+1}: \bV_h^n \to \bV_h^{n+1}$ of \cite{Karch:2026_3}.
For $\bw_h^n \in \bV_h^n$, it is defined as the solution $\bPi^{n+1}\bw_h^n\in\bV_h^{n+1}$ of
\begin{align}
    \label{EQ:ert}
    \dual{\grad\bPi^{n+1}\bw_h^n,\grad\bphi_h^{n+1}}=\dual{-\Delta_h^n\bw_h^n,\bphi_h^{n+1}}
    \qquad\text{for all }\bphi_h^{n+1}\in\bV_h^{n+1}
\end{align}
with the same mean value as $\bw_h^n$.

\subsection{Temporal error}\label{SEC:timedom}

To analyze the temporal discretization error, we consider the problem with smooth exact solution from \cite[Eq.~(9.2)]{AFKL:2021}.
We choose the domain $\Omega = (0, 1)^2$ with a final time $T = 0.1$, a damping parameter $\alpha = 0.2$, and the exchange parameter $\ell_\ex^2 = 1$.
We employ the polynomial degree $p=3$ on a uniform mesh consisting of $8 \times 8$ quadrilateral cells.
The external field $\bh_\ext$ is chosen such that the exact solution
\begin{align}
	\label{EQ: TimeDomEx}
	\bm(t, \bx) \coloneqq
	\begin{bmatrix}
		- h(x_1) \sin(3 \pi t/T) \\
		  \sqrt{1 - h(x_1)^2} \\
		- h(x_1) \cos(3 \pi t/T)
	\end{bmatrix}
\end{align}
is obtained with $h(x) = x^3 - 3x^2/2 + 1/4$.

\begin{figure}[htb!]
	\centering
	\resizebox{0.48\textwidth}{!}{%
		\begin{tikzpicture}

\definecolor{darkgray176}{RGB}{176,176,176}
\definecolor{darkorange2551490}{RGB}{255,149,0}
\definecolor{limegreen018569}{RGB}{0,185,69}
\definecolor{teal1293165}{RGB}{12,93,165}

\begin{axis}[
legend cell align={left},
legend style={
  fill opacity=0.8,
  draw opacity=1,
  text opacity=1,
  at={(0.97,0.03)},
  anchor=south east,
  draw=none
},
log basis x={10},
log basis y={10},
tick pos=both,
tick pos=both,
xmajorgrids,
xlabel={$\tau$},
xmode=log,
ymajorgrids,
ymode=log
]
\addplot [thick, teal1293165, dashed, mark=*, mark size=3, mark options={solid}]
table {%
0.0125 0.47707
0.00625 0.17118
0.003125 0.036749
0.0015625 0.0083241
0.00078125 0.0021033
0.00039063 0.00053146
};
\addlegendentry{$\errgrad$}
\addplot [thick, darkorange2551490, dashed, mark=*, mark size=3, mark options={solid}]
table {%
0.0125 0.041253
0.00625 0.074391
0.003125 0.014902
0.0015625 0.0021573
0.00078125 0.00028392
0.00039063 3.6286e-05
};
\addlegendentry{$\errnorm$}
\addplot [thick, limegreen018569, dashed, mark=*, mark size=3, mark options={solid}]
table {%
0.0125 1.95869572573179
0.00625 0.724613325160392
0.003125 0.208283673884921
0.0015625 0.054670472924148
0.00078125 0.0139081347189334
0.00039063 0.00350078164223363
};
\addlegendentry{$\sqrt{\estglobal{2}}$}
\addplot [thick, black, dashed]
table {%
0.0125 1.43121
0.00039063 0.00139770179610399
};
\addlegendentry{$\OO(\tau^2)$}
\addplot [thick, black, dotted]
table {%
0.0125 0.41253
0.00039063 1.2589899943688e-05
};
\addlegendentry{$\OO(\tau^3)$}
\end{axis}

\end{tikzpicture}
	}
	\caption{
        Example~\ref{SEC:timedom}:
        Convergence of the global a~posteriori time error estimator \eqref{EQ:estglobal-k} in comparison to the $L^\infty(\bH^1(\Omega))$ error $\errgrad$ and the normalization error $\errnorm$ \eqref{EQ:Def_errs} for the uniform \BDF{2} scheme.
	}
	\label{FIG:BDFuni_globalest_conv}
\end{figure}

We first investigate the uniform \BDF{2} scheme. Figure~\ref{FIG:BDFuni_globalest_conv} shows the convergence of the global a~posteriori time error estimator \eqref{EQ:estglobal-k} alongside the $L^\infty(\bH^1(\Omega))$ error $\errgrad$ and the unit-length normalization error $\errnorm$ defined in \eqref{EQ:Def_errs}.
In particular, we consider $\errnorm$ since we do not explicitly enforce the pointwise unit-length constraint via projection or normalization steps during the time evolution.
The numerical results demonstrate the optimal convergence rate of $\OO(\tau^2)$ for both the global time error estimator and the gradient error $\errgrad$.
In contrast, the normalization error $\errnorm$ exhibits an additional degree of convergence.

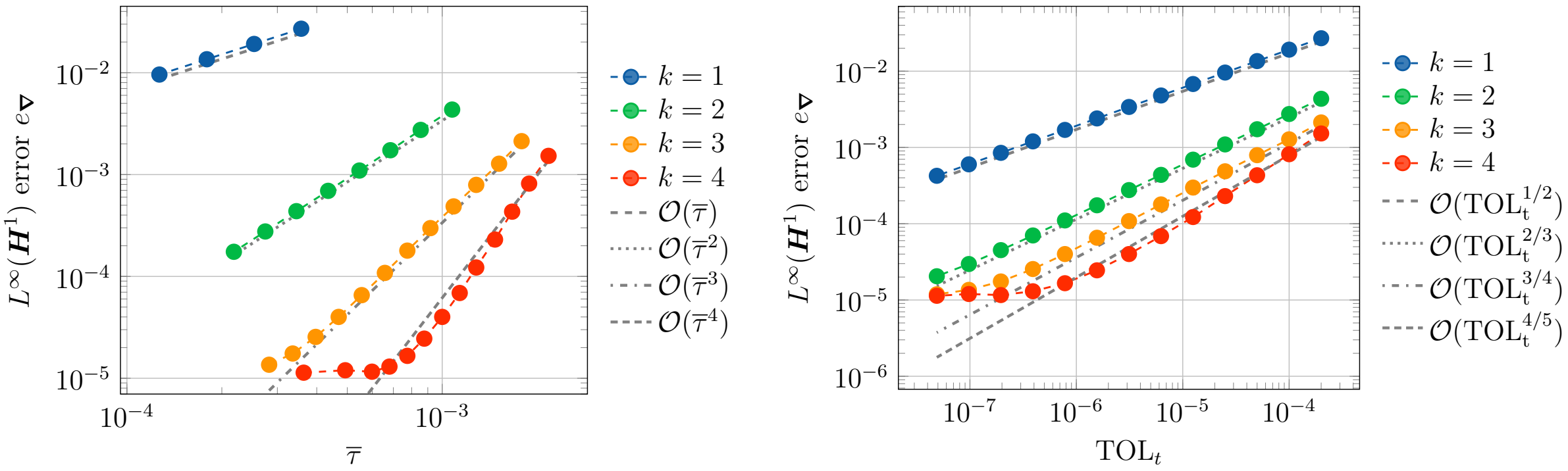
\begin{figure}[htb!]
	\centering
	\resizebox{!}{4.7cm}{%
		\begin{tikzpicture}

\definecolor{darkgray176}{RGB}{176,176,176}
\definecolor{darkorange2551490}{RGB}{255,149,0}
\definecolor{limegreen018569}{RGB}{0,185,69}
\definecolor{orangered255440}{RGB}{255,44,0}
\definecolor{teal1293165}{RGB}{12,93,165}

\begin{axis}[
legend cell align={left},
legend style={
  fill opacity=0.8,
  draw opacity=1,
  text opacity=1,
  at={(1.03,0.5)},
  anchor=west,
  draw=none
},
log basis x={10},
log basis y={10},
tick pos=both,
xmajorgrids,
xmode=log,
ylabel={$L^\infty(\bH^1)$ error $\errgrad$},
xlabel={$\bar \tau$},
ymajorgrids,
ymin=0.7e-5, ymax=0.044896744949784,
ymode=log
]
\addplot [thick, teal1293165, dashed, mark=*, mark size=3, mark options={solid}]
table {%
0.000357142785714286 0.027051
0.000253164481012658 0.019168
0.000179210931899642 0.013566
0.000126741871989861 0.0095971
};
\addlegendentry{$k=1$}
\addplot [thick, limegreen018569, dashed, mark=*, mark size=3, mark options={solid}]
table {%
0.00107527021505376 0.0043478
0.000854700743589743 0.0027447
0.000684931369863014 0.001734
0.000546448639344262 0.0010957
0.000434782034782609 0.00069221
0.000344826651724138 0.00043725
0.000274725725274725 0.00027622
0.000218343731441048 0.00017455
};
\addlegendentry{$k=2$}
\addplot [thick, darkorange2551490, dashed, mark=*, mark size=3, mark options={solid}]
table {%
0.00178571607142857 0.0021291
0.00151515272727273 0.0012785
0.00128205115384615 0.00079226
0.00108695914130435 0.00048706
0.000917430532110091 0.0002981
0.000775193240310078 0.0001792
0.000657894328947368 0.00010828
0.000555556144444444 6.5508e-05
0.000469483638497652 4.0041e-05
0.000396823261904762 2.5473e-05
0.000335569444630872 1.7503e-05
0.000282489683333333 1.3581e-05
};
\addlegendentry{$k=3$}
\addplot [thick, orangered255440, dashed, mark=*, mark size=3, mark options={solid}]
table {%
0.002173915 0.0015262
0.00188678698113208 0.00081544
0.0016666685 0.0004323
0.00147059295588235 0.00023031
0.00128204958974359 0.00012239
0.001136359875 6.8757e-05
0.00100000779 4.004e-05
0.000877201403508772 2.4499e-05
0.000775194302325581 1.66e-05
0.000680272170068027 1.302e-05
0.000598802739520958 1.1606e-05
0.000492610920689655 1.1985e-05
0.000363636312727273 1.1349e-05
};
\addlegendentry{$k=4$}
\addplot [very thick, gray, dashed]
table {%
0.000357142785714286 0.0243459
0.000126741871989861 0.00863980756353976
};
\addlegendentry{$\OO(\bar \tau)$}
\addplot [very thick, gray, dotted]
table {%
0.00107527021505376 0.00391302
0.000218343731441048 0.000161346032894839
};
\addlegendentry{$\OO(\bar \tau^2)$}
\addplot [very thick, gray, dash pattern=on 1pt off 3pt on 3pt off 3pt]
table {%
0.00178571607142857 0.00191619
0.000282489683333333 7.58593510058819e-06
};
\addlegendentry{$\OO(\bar \tau^3)$}
\addplot [very thick, gray, densely dashed]
table {%
0.002173915 0.00137358
0.000363636312727273 1.07535709142383e-06
};
\addlegendentry{$\OO(\bar \tau^4)$}
\end{axis}

\end{tikzpicture}
	}
    \resizebox{!}{4.7cm}{%
		\begin{tikzpicture}

\definecolor{darkgray176}{RGB}{176,176,176}
\definecolor{darkorange2551490}{RGB}{255,149,0}
\definecolor{limegreen018569}{RGB}{0,185,69}
\definecolor{orangered255440}{RGB}{255,44,0}
\definecolor{teal1293165}{RGB}{12,93,165}

\begin{axis}[
legend cell align={left},
legend style={
  fill opacity=0.8,
  draw opacity=1,
  text opacity=1,
  at={(1.03,0.5)},
  anchor=west,
  draw=none
},
log basis x={10},
log basis y={10},
tick pos=both,
xmajorgrids,
xmode=log,
ylabel={$L^\infty(\bH^1)$ error $\errgrad$},
xlabel={$\tol_t$},
ymajorgrids,
ymode=log
]
\addplot [thick, teal1293165, dashed, mark=*, mark size=3, mark options={solid}]
table {%
0.0002 0.027051
0.0001 0.019168
5e-05 0.013566
2.5e-05 0.0095971
1.25e-05 0.0067901
6.25e-06 0.0048032
3.125e-06 0.0033976
1.5625e-06 0.0024027
7.8125e-07 0.0016991
3.9063e-07 0.0012017
1.9531e-07 0.00084976
9.7656e-08 0.00060095
4.8828e-08 0.00042502
};
\addlegendentry{$k=1$}
\addplot [thick, limegreen018569, dashed, mark=*, mark size=3, mark options={solid}]
table {%
0.0002 0.0043478
0.0001 0.0027447
5e-05 0.001734
2.5e-05 0.0010957
1.25e-05 0.00069221
6.25e-06 0.00043725
3.125e-06 0.00027622
1.5625e-06 0.00017455
7.8125e-07 0.00011046
3.9063e-07 7.0189e-05
1.9531e-07 4.5058e-05
9.7656e-08 2.9631e-05
4.8828e-08 2.0489e-05
};
\addlegendentry{$k=2$}
\addplot [thick, darkorange2551490, dashed, mark=*, mark size=3, mark options={solid}]
table {%
0.0002 0.0021291
0.0001 0.0012785
5e-05 0.00079226
2.5e-05 0.00048706
1.25e-05 0.0002981
6.25e-06 0.0001792
3.125e-06 0.00010828
1.5625e-06 6.5508e-05
7.8125e-07 4.0041e-05
3.9063e-07 2.5473e-05
1.9531e-07 1.7503e-05
9.7656e-08 1.3581e-05
4.8828e-08 1.1888e-05
};
\addlegendentry{$k=3$}

\addplot [thick, orangered255440, dashed, mark=*, mark size=3, mark options={solid}]
table {%
0.0002 0.0015262
0.0001 0.00081544
5e-05 0.0004323
2.5e-05 0.00023031
1.25e-05 0.00012239
6.25e-06 6.8757e-05
3.125e-06 4.004e-05
1.5625e-06 2.4499e-05
7.8125e-07 1.66e-05
3.9063e-07 1.302e-05
1.9531e-07 1.1606e-05
9.7656e-08 1.1985e-05
4.8828e-08 1.1349e-05
};
\addlegendentry{$k=4$}
\addplot [very thick, gray, dashed]
table {%
0.0002 0.0243459
4.8828e-08 0.000380404200581688
};
\addlegendentry{$\OO(\tolt^{1/2})$}
\addplot [very thick, gray, dotted]
table {%
0.0002 0.00391302
4.8828e-08 1.52852082881889e-05
};
\addlegendentry{$\OO(\tolt^{2/3})$}
\addplot [very thick, gray, dash pattern=on 1pt off 3pt on 3pt off 3pt]
table {%
0.0002 0.00191619
4.8828e-08 3.7425514080352e-06
};
\addlegendentry{$\OO(\tolt^{3/4})$}
\addplot [very thick, gray, densely dashed]
table {%
0.0002 0.00137358
4.8828e-08 1.76996676189604e-06
};
\addlegendentry{$\OO(\tolt^{4/5})$}
\end{axis}

\end{tikzpicture}
	}
	\caption{
        Example~\ref{SEC:timedom}:
        Error convergence for the variable step-size \BDF{k} methods with $k \in \{1, 2, 3, 4\}$.
        The left plot shows the $L^\infty(\bH^1(\Omega))$ error $\errgrad$ against the mean time-step size $\bar \tau$.
        The right plot shows the $L^\infty(\bH^1(\Omega))$ error $\errgrad$ against the prescribed time tolerance $\tol_t$.
	}
	\label{FIG:BDFadapt_vs_err}
\end{figure}

Next, we evaluate the adaptive time-stepping strategy outlined in Section~\ref{SEC:timestepping_orderselection}.
We test the variable step-size \BDF{k} methods for orders $k \in \{1, 2, 3, 4\}$.
Figure~\ref{FIG:BDFadapt_vs_err} displays the convergence behavior with respect to the mean time-step size $\bar{\tau} \coloneqq T/N_t$ (left) and the prescribed temporal tolerance $\tol_t$ (right).
The higher-order schemes achieve a lower error at any fixed mean step size $\bar{\tau}$ (left).
For this smooth solution, we observe the expected asymptotic rates of $\OO(\bar \tau^k)$ and $\OO(\tol_t^{k/(k+1)})$.
At $\errgrad \approx 10^{-5}$ saturation occurs due to the fixed spatial discretization.
The fractional scaling w.r.t.\ the tolerance results from the LTE time-step control.
We adapt the LTE such that $T^{n, (k)} \sim \tau^{k+1} \sim \tol_t$.
Since the error scales as $\errgrad \sim \tau^k$ for \BDF{k}, substituting $\tau^{k+1} \sim \tol_t$ yields the relation $\errgrad \sim \tol_t^{k/(k+1)}$, which is in agreement with the observed rates shown in Figure~\ref{FIG:BDFadapt_vs_err} (right).

\subsection{Spatial error}\label{SEC:spacedom}

\begin{figure}[htb!]
    \centering
    \begin{subfigure}{0.48\textwidth}
        \centering
        \resizebox{\textwidth}{!}{%
            \begin{tikzpicture}

\definecolor{darkgray176}{RGB}{176,176,176}
\definecolor{darkorange2551490}{RGB}{255,149,0}
\definecolor{gray}{RGB}{128,128,128}
\definecolor{limegreen018569}{RGB}{0,185,69}
\definecolor{teal1293165}{RGB}{12,93,165}

\begin{axis}[
legend cell align={left},
legend style={
  fill opacity=0.8,
  draw opacity=1,
  text opacity=1,
  at={(0.97,0.03)},
  anchor=south east,
  draw=none
},
log basis x={10},
log basis y={10},
width=10cm,
height=7cm,
tick pos=both,
xlabel={mesh size $h$},
xmajorgrids,
xmode=log,
ymajorgrids,
ymin = 0.09, ymax = 4,
ymode=log
]
\addplot [very thick, gray, dashed]
table {%
0.125 1.16948945998456
0.030303 0.283512312847297
};
\addlegendentry{$\OO(h^1)$}
\addplot [teal1293165, very thick, mark=square*, mark size=3, mark options={solid}]
table {%
0.125 1.4723
0.1 1.2384
0.076923 0.93546
0.0625 0.7619
0.05 0.60931
0.038462 0.46973
0.030303 0.37046
};
\addlegendentry{$\errgrad$}
\addplot [limegreen018569, very thick, mark=*, mark size=3, mark options={solid}]
table {%
0.125 2.574768
0.1 2.197468
0.076923 1.803424
0.0625 1.509368
0.05 1.233848
0.038462 0.963872
0.030303 0.76608
};
\addlegendentry{$\max_n \cellest{1}$}
\addplot [darkorange2551490, very thick, mark=triangle*, mark size=4, mark options={solid}]
table {%
0.125 2.19912
0.1 1.956948
0.076923 1.661268
0.0625 1.418172
0.05 1.176756
0.038462 0.930006
0.030303 0.74403
};
\addlegendentry{$\max_n \faceest{1}$}
\end{axis}

\end{tikzpicture}
        }
        \caption{$p = 1$}
    \end{subfigure}
    \hfill
    \begin{subfigure}{0.48\textwidth}
        \centering
        \resizebox{\textwidth}{!}{%
            \begin{tikzpicture}

\definecolor{darkgray176}{RGB}{176,176,176}
\definecolor{darkorange2551490}{RGB}{255,149,0}
\definecolor{gray}{RGB}{128,128,128}
\definecolor{limegreen018569}{RGB}{0,185,69}
\definecolor{teal1293165}{RGB}{12,93,165}

\begin{axis}[
legend cell align={left},
legend style={
  fill opacity=0.8,
  draw opacity=1,
  text opacity=1,
  at={(0.97,0.03)},
  anchor=south east,
  draw=none
},
log basis x={10},
log basis y={10},
width=10cm,
height=7cm,
tick pos=both,
xlabel={mesh size $h$},
xmajorgrids,
xmode=log,
ymajorgrids,
ymode=log
]
\addplot [very thick, gray, dotted]
table {%
0.125 0.30877921468437
0.030303 0.0181467678751882
};
\addlegendentry{$\OO(h^2)$}
\addplot [very thick, gray, dash pattern=on 1pt off 3pt on 3pt off 3pt]
table {%
0.125 0.816191558676042
0.030303 0.0116283725512189
};
\addlegendentry{$\OO(h^3)$}
\addplot [teal1293165, very thick, mark=square*, mark size=3, mark options={solid}]
table {%
0.125 0.38873
0.1 0.22433
0.076923 0.14912
0.0625 0.099517
0.05 0.065989
0.038462 0.039114
0.030303 0.024355
};
\addlegendentry{$\errgrad$}
\addplot [limegreen018569, very thick, mark=*, mark size=3, mark options={solid}]
table {%
0.125 0.8843
0.1 0.52534
0.076923 0.33368
0.0625 0.22098
0.05 0.144798
0.038462 0.08584
0.030303 0.053438
};
\addlegendentry{$\max_n \cellest{2}$}
\addplot [darkorange2551490, very thick, mark=triangle*, mark size=4, mark options={solid}]
table {%
0.125 0.648324
0.1 0.3093876
0.076923 0.1834992
0.0625 0.1047852
0.05 0.0616752
0.038462 0.0292392
0.030303 0.0148068
};
\addlegendentry{$\max_n \faceest{2}$}
\end{axis}

\end{tikzpicture}
        }
        \caption{$p = 2$}
    \end{subfigure}

    \vspace{0.5cm}

    \begin{subfigure}{0.48\textwidth}
        \centering
        \resizebox{\textwidth}{!}{%
            \begin{tikzpicture}

\definecolor{darkgray176}{RGB}{176,176,176}
\definecolor{darkorange2551490}{RGB}{255,149,0}
\definecolor{gray}{RGB}{128,128,128}
\definecolor{limegreen018569}{RGB}{0,185,69}
\definecolor{teal1293165}{RGB}{12,93,165}

\begin{axis}[
legend cell align={left},
legend style={
  fill opacity=0.8,
  draw opacity=1,
  text opacity=1,
  at={(0.97,0.03)},
  anchor=south east,
  draw=none
},
log basis x={10},
log basis y={10},
width=10cm,
height=7cm,
tick pos=both,
xlabel={mesh size $h$},
xmajorgrids,
xmode=log,
ymajorgrids,
ymode=log
]
\addplot [very thick, gray, dash pattern=on 1pt off 3pt on 3pt off 3pt]
table {%
0.125 0.0634676202827048
0.030303 0.00090423029464278
};
\addlegendentry{$\OO(h^3)$}
\addplot [teal1293165, very thick, mark=square*, mark size=3, mark options={solid}]
table {%
0.125 0.079901
0.1 0.057298
0.076923 0.024251
0.0625 0.013547
0.05 0.0061971
0.038462 0.0029435
0.030303 0.0014493
};
\addlegendentry{$\errgrad$}
\addplot [limegreen018569, very thick, mark=*, mark size=3, mark options={solid}]
table {%
0.125 0.181188
0.1 0.1167912
0.076923 0.053184
0.0625 0.030024
0.05 0.0146532
0.038462 0.00692208
0.030303 0.00342192
};
\addlegendentry{$\max_n \cellest{3}$}
\addplot [darkorange2551490, very thick, mark=triangle*, mark size=4, mark options={solid}]
table {%
0.125 0.091314
0.1 0.062841
0.076923 0.034104
0.0625 0.0208839
0.05 0.0117213
0.038462 0.0058104
0.030303 0.00298959
};
\addlegendentry{$\max_n \faceest{3}$}
\end{axis}

\end{tikzpicture}
        }
        \caption{$p = 3$}
    \end{subfigure}
    \hfill
    \begin{subfigure}{0.48\textwidth}
        \centering
        \resizebox{\textwidth}{!}{%
            \begin{tikzpicture}

\definecolor{darkgray176}{RGB}{176,176,176}
\definecolor{darkorange2551490}{RGB}{255,149,0}
\definecolor{gray}{RGB}{128,128,128}
\definecolor{limegreen018569}{RGB}{0,185,69}
\definecolor{teal1293165}{RGB}{12,93,165}

\begin{axis}[
legend cell align={left},
legend style={
  fill opacity=0.8,
  draw opacity=1,
  text opacity=1,
  at={(0.97,0.03)},
  anchor=south east,
  draw=none
},
log basis x={10},
log basis y={10},
width=10cm,
height=7cm,
tick pos=both,
xlabel={mesh size $h$},
xmajorgrids,
xmode=log,
ymajorgrids,
ymode=log
]
\addplot [very thick, gray, densely dashed]
table {%
0.125 0.0187024582865832
0.030303 6.45953336868374e-05
};
\addlegendentry{$\OO(h^4)$}
\addplot [very thick, gray, loosely dashdotted]
table {%
0.125 0.139926708306143
0.030303 0.000117159816236665
};
\addlegendentry{$\OO(h^5)$}
\addplot [teal1293165, very thick, mark=square*, mark size=3, mark options={solid}]
table {%
0.125 0.023545
0.1 0.0066021
0.076923 0.0031079
0.0625 0.0011593
0.05 0.00072357
0.038462 0.00023343
0.030303 9.1169e-05
};
\addlegendentry{$\errgrad$}
\addplot [limegreen018569, very thick, mark=*, mark size=3, mark options={solid}]
table {%
0.125 0.0457408
0.1 0.0158416
0.076923 0.00674488
0.0625 0.00259648
0.05 0.0015416
0.038462 0.000502728
0.030303 0.000196528
};
\addlegendentry{$\max_n \cellest{4}$}
\addplot [darkorange2551490, very thick, mark=triangle*, mark size=4, mark options={solid}]
table {%
0.125 0.035148
0.1 0.0119364
0.076923 0.00496416
0.0625 0.001676016
0.05 0.001109208
0.038462 0.00030048
0.030303 0.0001017888
};
\addlegendentry{$\max_n \faceest{4}$}
\end{axis}

\end{tikzpicture}
        }
        \caption{$p = 4$}
    \end{subfigure}

    \caption{
        Example~\ref{SEC:spacedom}: Face and cell residual estimators \eqref{EQ:face-est}--\eqref{EQ:cell-est} using the scaling constants given in Table~\ref{Table:Const-apost} in comparison to the $\bH^1$-error for finite element polynomial degrees $p=1, 2, 3, 4$ and uniform mesh size $h$.
    }
    \label{FIG:equilibrated-est}
\end{figure}
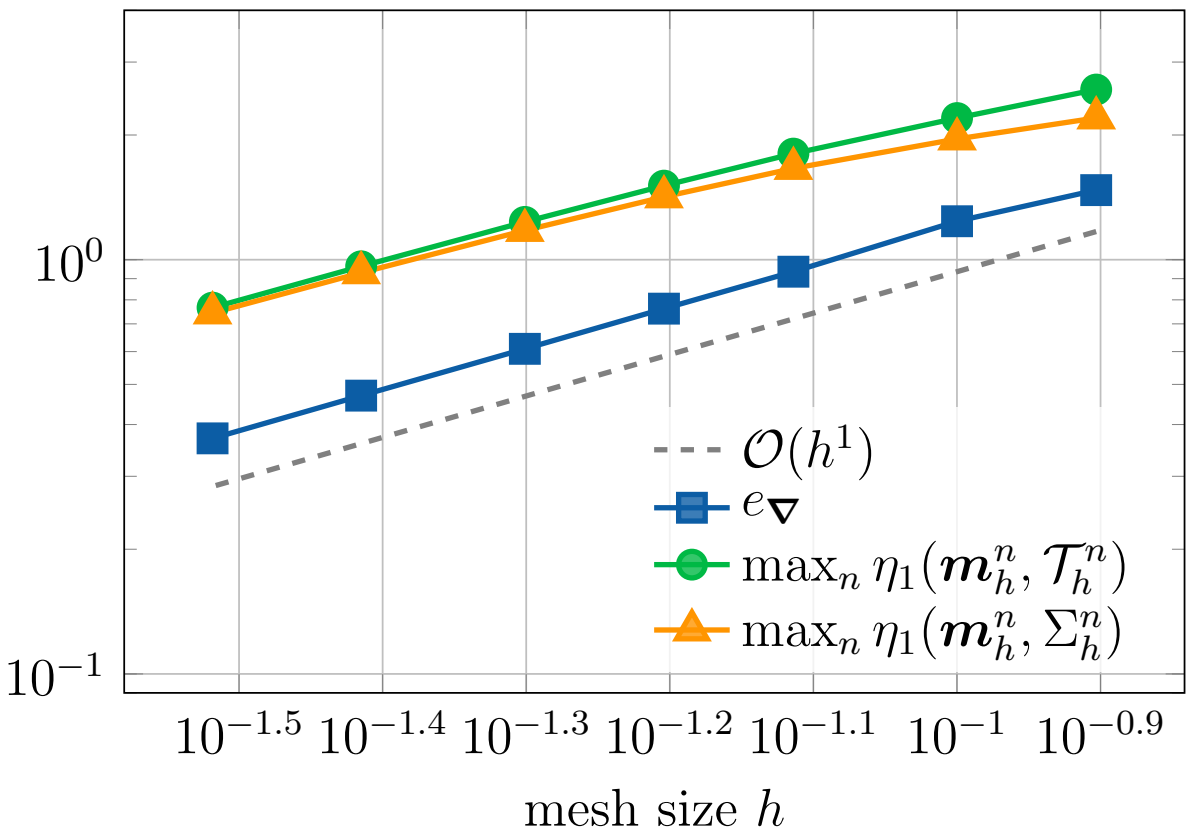
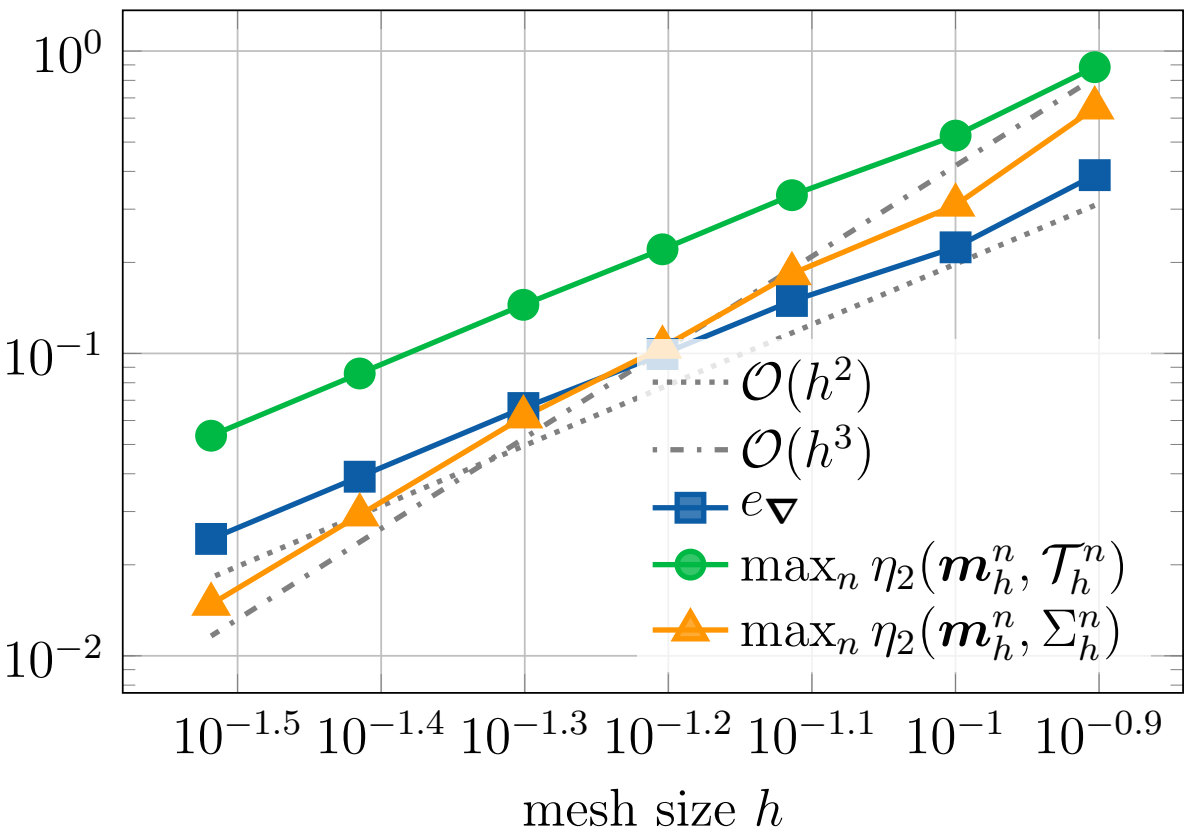
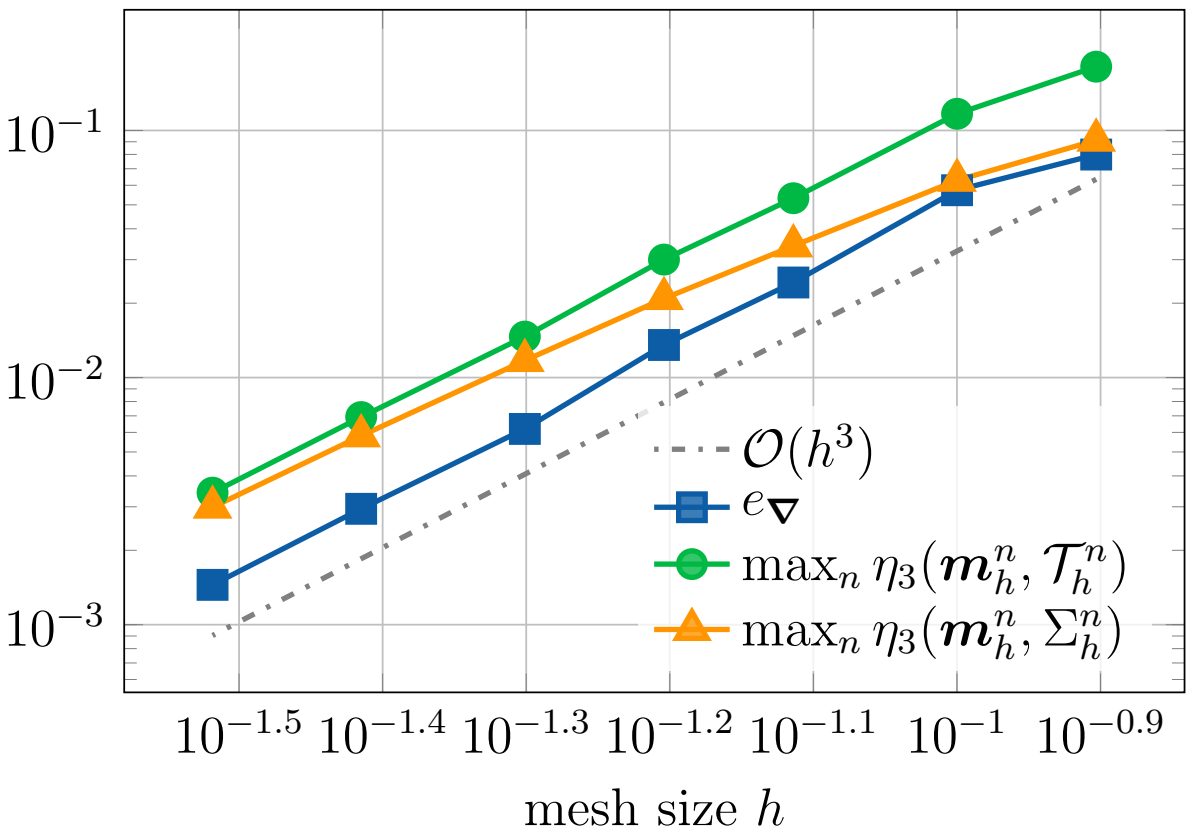
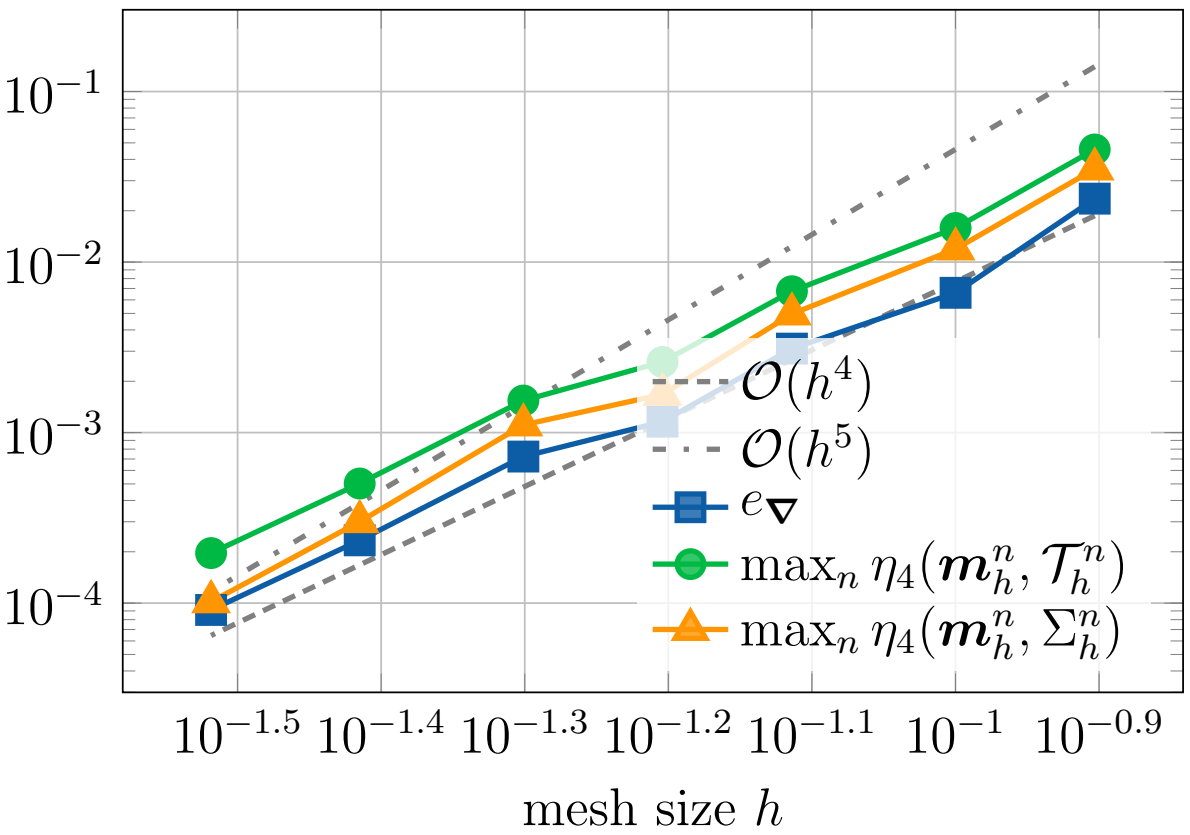

We consider the example from \cite[Eq.~(9.1)]{AFKL:2021}, which is constructed in such a way that the spatial error dominates.
The domain is $\Omega = (0,1)^2$, the damping parameter $\alpha = 0.2$, the exchange length $\ell_\ex^2 = 1$, the final time $T = 0.01$ and $T_0 = 0.06$.
Let
\begin{align}
	d(\bx) \coloneqq (x_1 - 1/2)^2 + (x_2 - 1/2)^2,\qq
    g(t) \coloneqq \frac{T_0 + 0.1}{T_0 + 0.1 - t}
\end{align}
for $\bx = (x_1, x_2)^\trp \in \R^2$ and $t \in [0, T]$.
Then, for the constant $C = 400$, we choose the external field $\bh_\ext$ such that we obtain the exact solution
\begin{align}
	\label{EQ: SpaceDomEx}
	\bm(t, \bx) \coloneqq
	\begin{bmatrix}
		C \exp{\Big(\frac{-g(t)}{1/4 - d(\bx)}\Big) (x_1 - 1/2)} \\
		C \exp{\Big(\frac{-g(t)}{1/4 - d(\bx)}\Big) (x_2 - 1/2)} \\
		\sqrt{1 - C^2 \exp{\Big(\frac{-2g(t)}{1/4 - d(\bx)}\Big)
        d(\bx)}}
	\end{bmatrix}
\end{align}
if $d(\bx) \le 1/4$ and otherwise by $\bm(\bx, t) \coloneqq [0, 0, 1]^\trp$ for $(t, \bx) \in [0, T] \times \Omega$.
The right-hand side is chosen accordingly.
As demonstrated in Figure~\ref{FIG:equilibrated-est}, we obtain the expected convergence rates for the face and cell residual estimators \eqref{EQ:face-est}--\eqref{EQ:cell-est} with respect to the uniform mesh size $h$.
For even finite element polynomial degrees, the face residual estimator \eqref{EQ:face-est} converges with an additional order in comparison to the discretization error \cite{Yu:1991_1, Yu:1991_2}.

\subsection{Moving bump}\label{EX:bump}

\begin{figure}[htb!]
  \centering
  \begin{subfigure}[b]{0.34\textwidth}
    \centering
    \includegraphics[width=\textwidth]{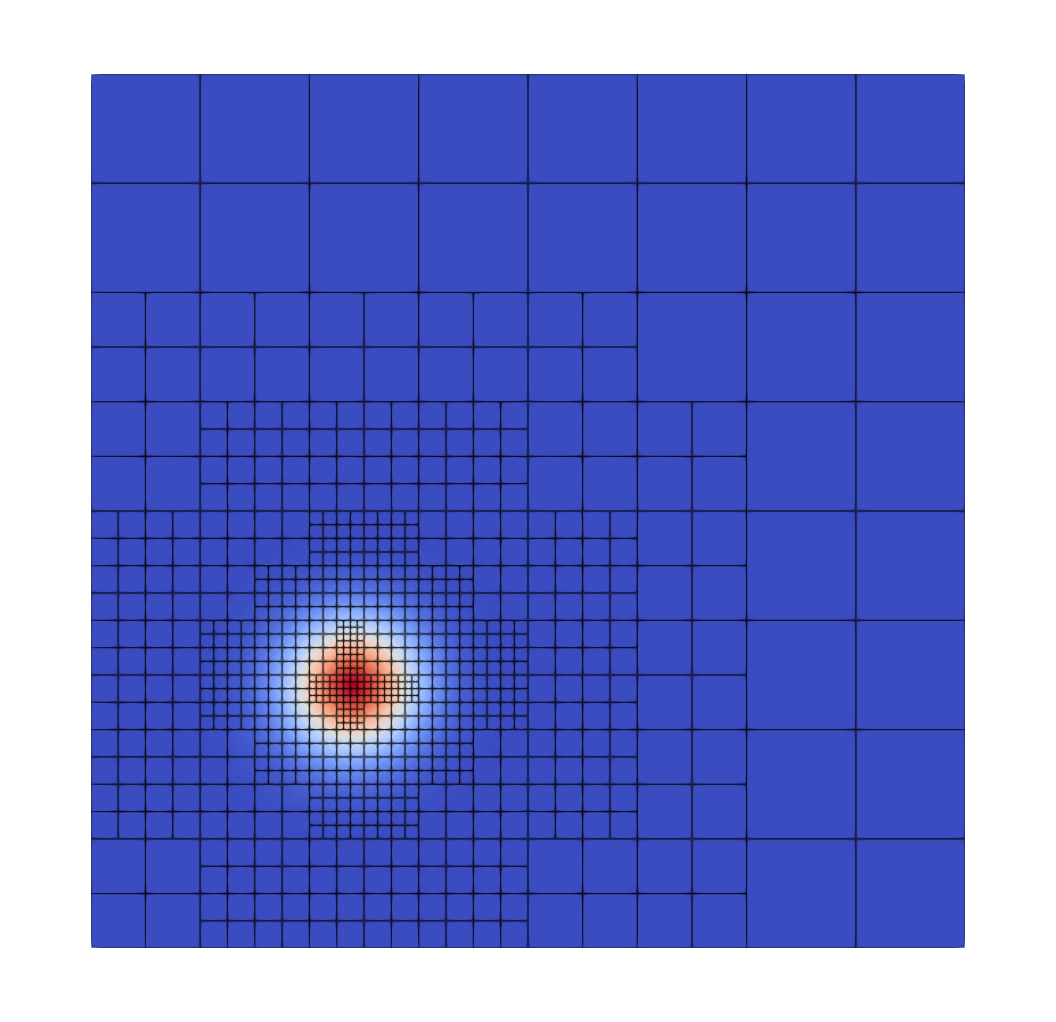}
    \caption{$t = 0$}
  \end{subfigure}
  \hspace{-0.8cm}
  \begin{subfigure}[b]{0.34\textwidth}
    \centering
    \includegraphics[width=\textwidth]{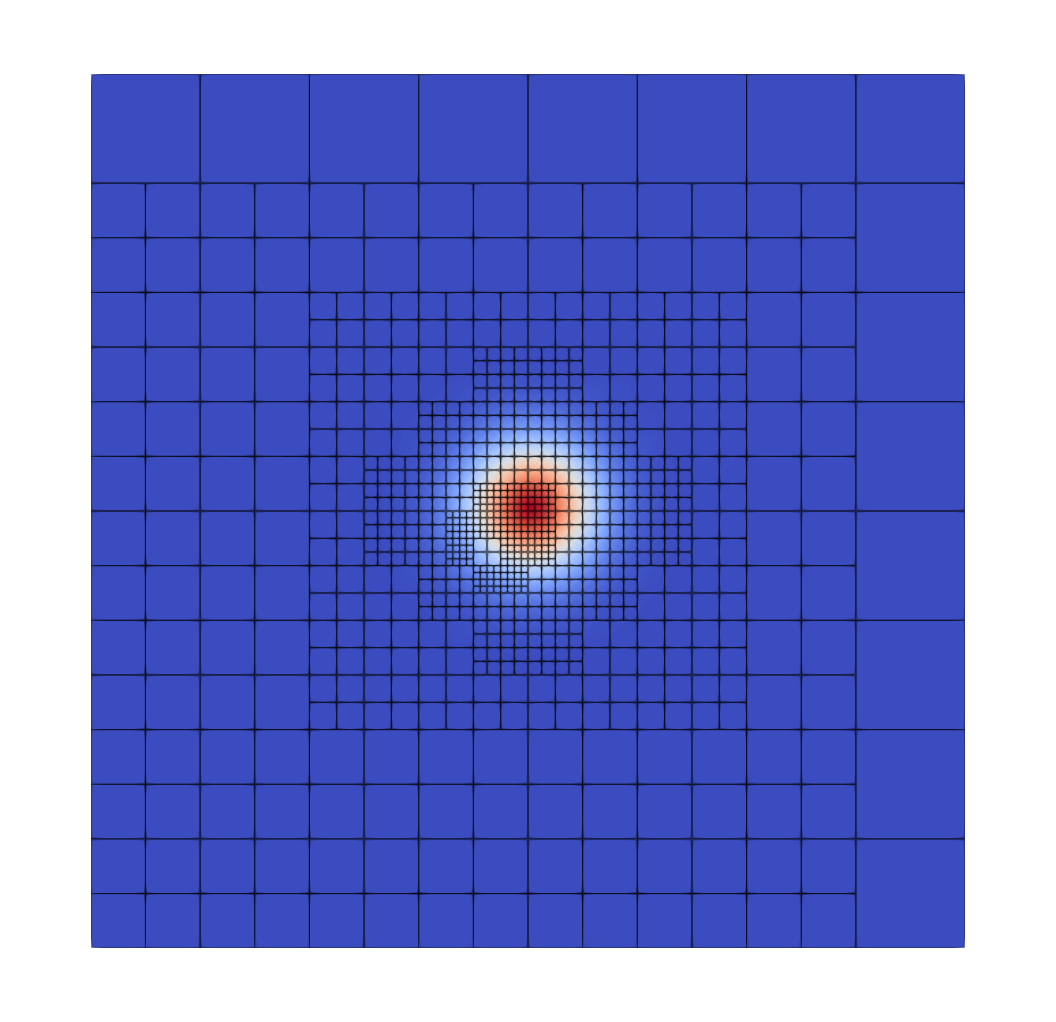}
    \caption{$t \approx T/2 = 0.2$}
  \end{subfigure}
  \hspace{-0.8cm}
  \begin{subfigure}[b]{0.34\textwidth}
    \centering
    \includegraphics[width=\textwidth]{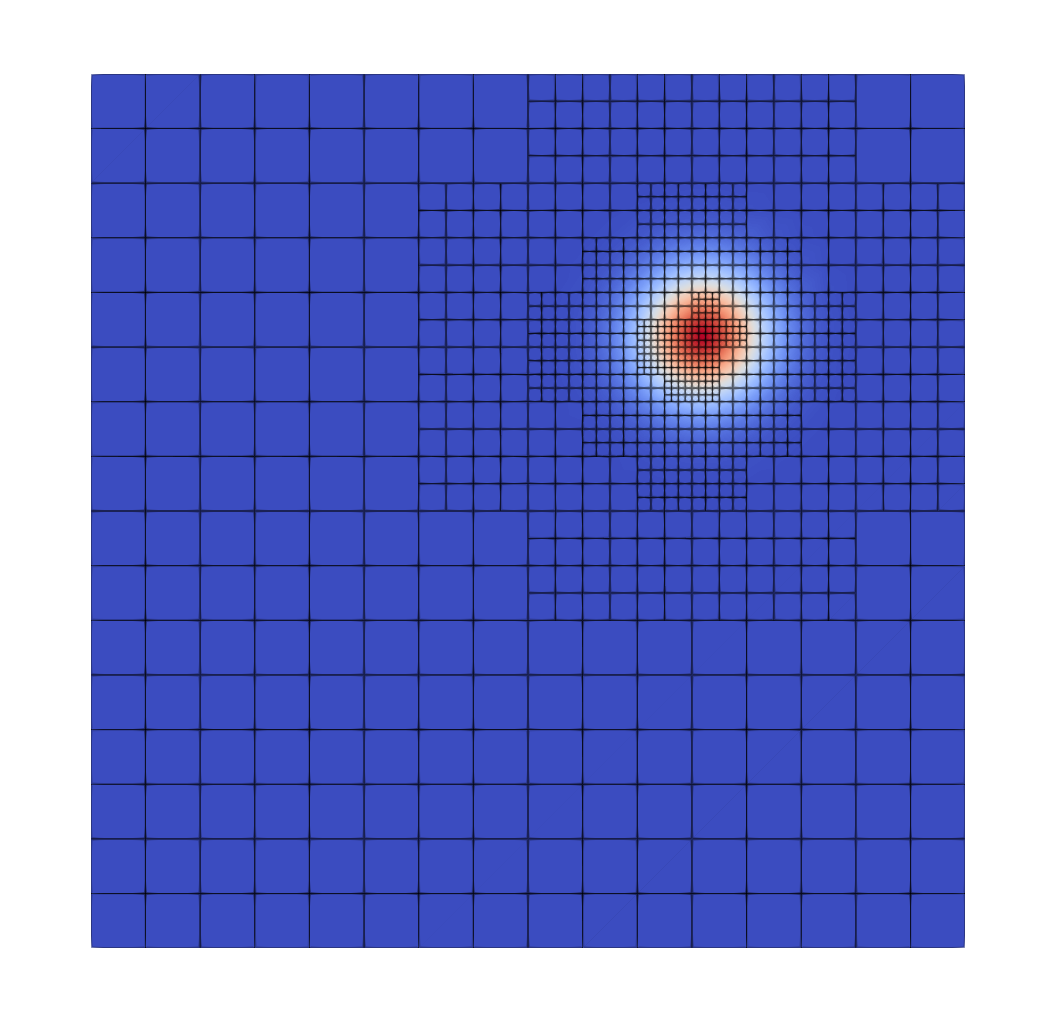}
    \caption{$t = T = 0.4$}
  \end{subfigure}
  \caption{
  Example~\ref{EX:bump}: Spatial mesh for the adaptive simulation with \BDFott{}, polynomial degree $p=3$ and the tolerances $\tolt=10^{-6}$ and $\tols=2\cdot10^{-3}$.
  The color represents the $z$-component of $\bm_h^n$, ranging from $0$ to $1/\sqrt2$.
  }
  \label{FIG:mesh-bump}
\end{figure}

\begin{figure}[htb!]
    \centering
    \begin{subfigure}{0.48\textwidth}
        \centering
        \resizebox{\textwidth}{!}{%
            \input{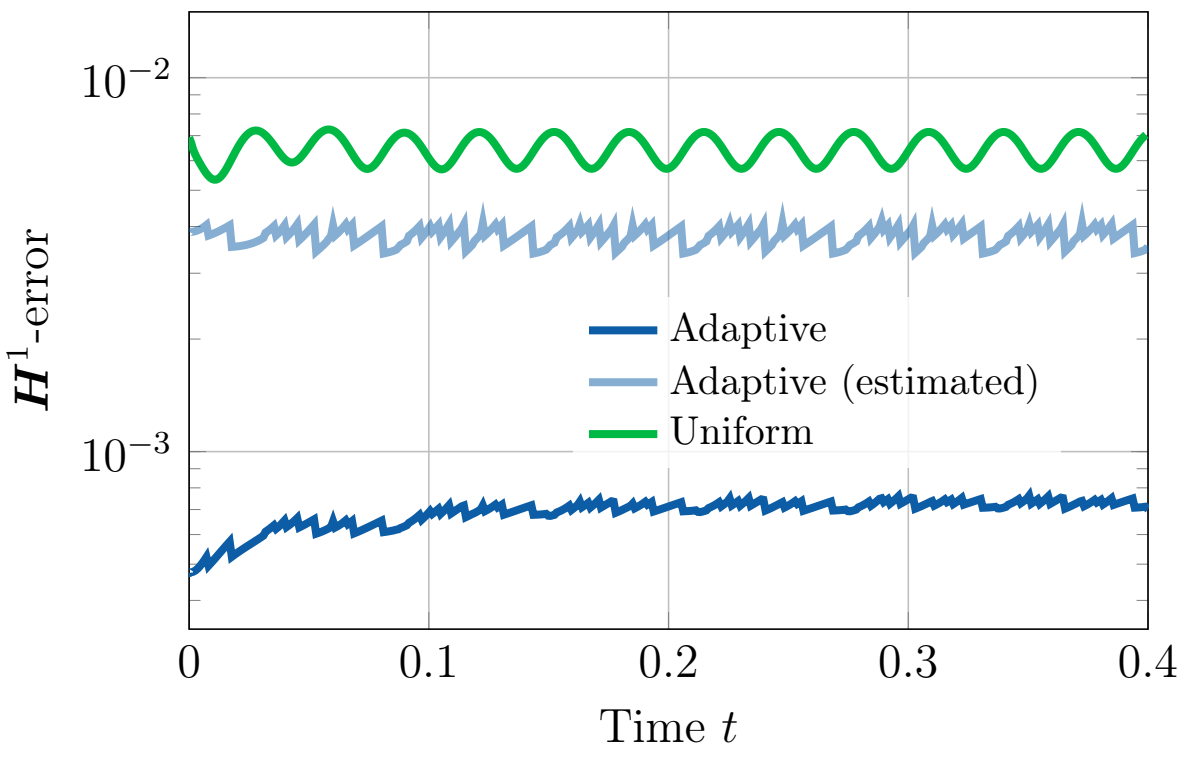}
        }
        \caption{(Estimated) $\bH^1$-error}
        \label{FIG bump error evolution 1}
    \end{subfigure}
    \hfill
    \begin{subfigure}{0.48\textwidth}
        \centering
        \resizebox{\textwidth}{!}{%
            \input{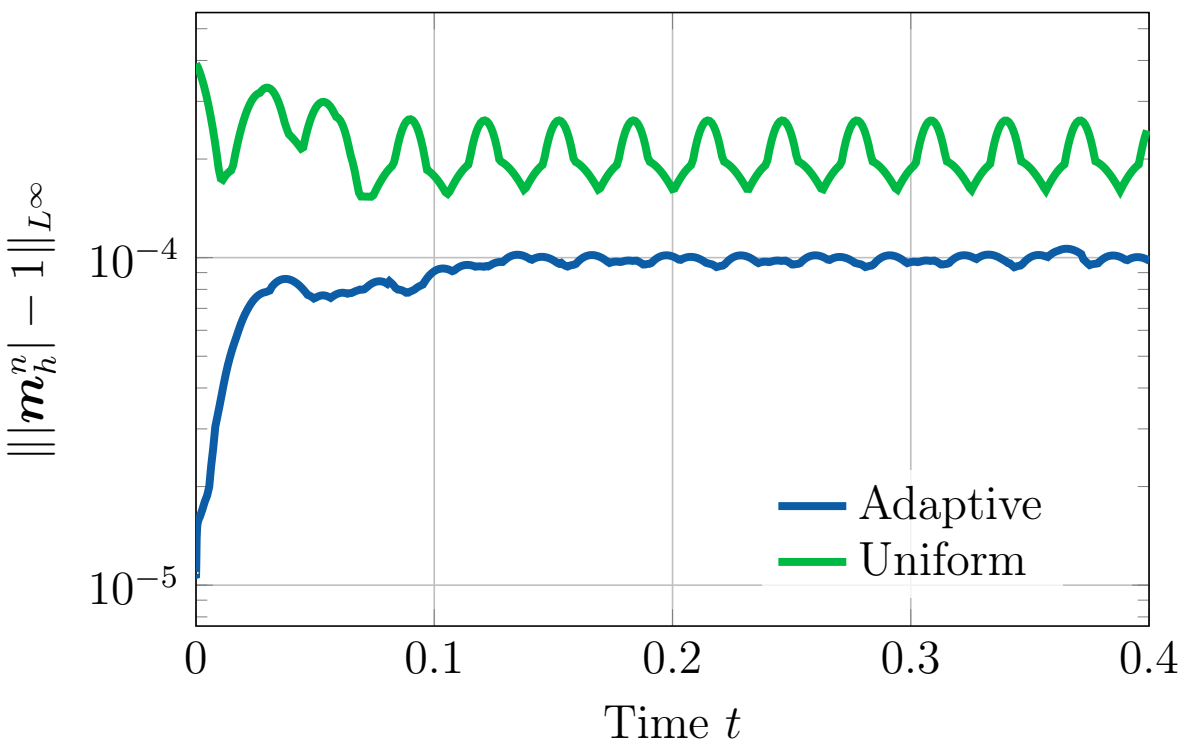}
        }
        \caption{Normalization error}
        \label{FIG bump error evolution 2}
    \end{subfigure}

    \vspace{0.5cm}

    \begin{subfigure}{0.48\textwidth}
        \centering
        \resizebox{\textwidth}{!}{%
            \input{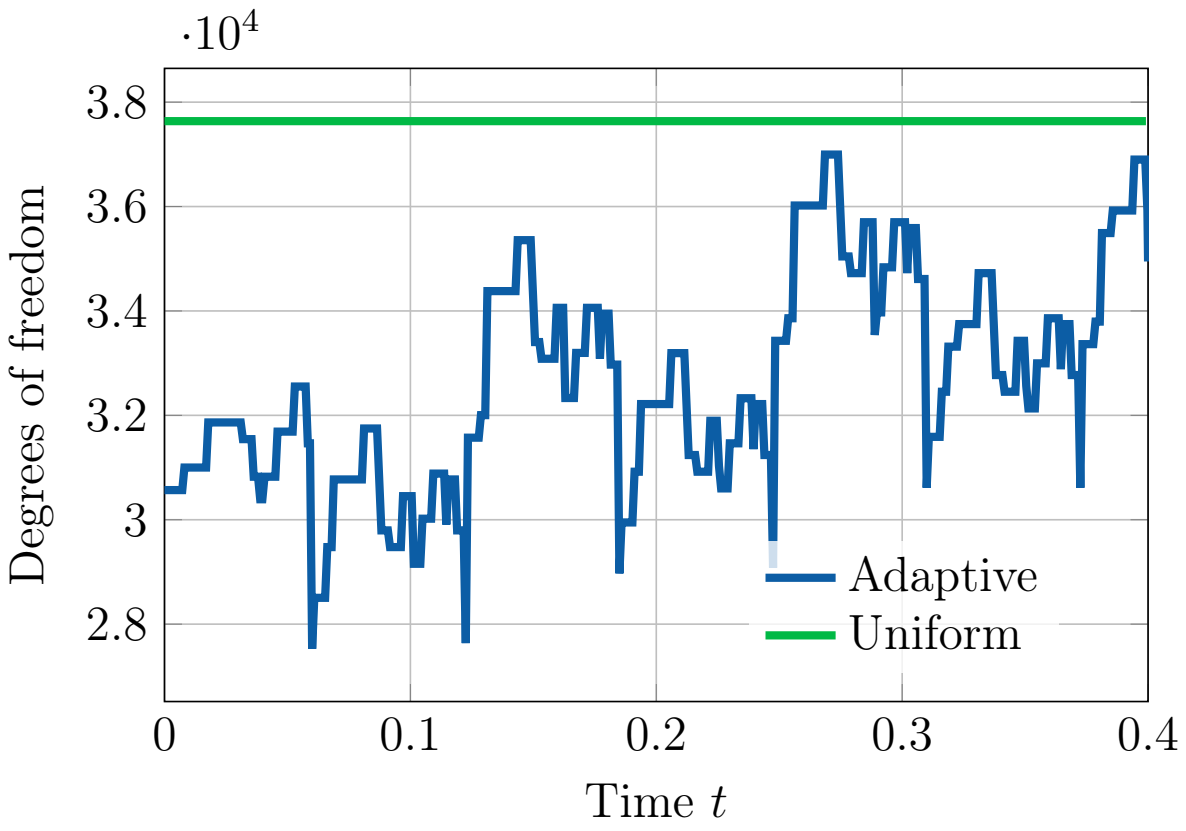}
        }
        \caption{Degrees of freedom}
        \label{FIG bump error evolution 3}
    \end{subfigure}
    \hfill
    \begin{subfigure}{0.48\textwidth}
        \centering
        \resizebox{\textwidth}{!}{%
            \input{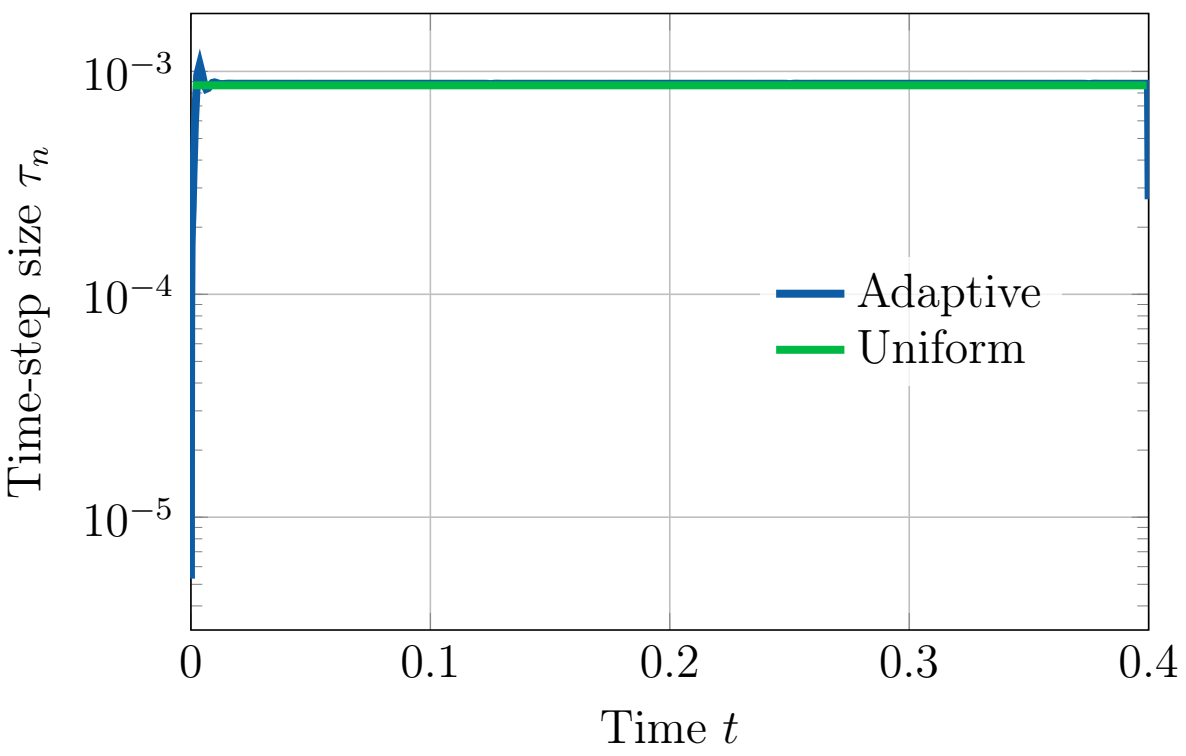}
        }
        \caption{Time-step size}
        \label{FIG bump error evolution 4}
    \end{subfigure}

    \caption{
        Example~\ref{EX:bump}:
        Results for uniform and adaptive simulations.
        We apply the adaptive algorithm with \BDFott{} and polynomial degree $p=3$ with the tolerances $\tolt=10^{-6}$ and $\tols=2\cdot10^{-3}$.
        In total $N_t = 462$ time-steps are performed.
        The uniform simulation is applied with mesh size $h=1/32$ and time-step size $\tau = T/N_t$.
    }
    \label{FIG bump error evolution}
\end{figure}

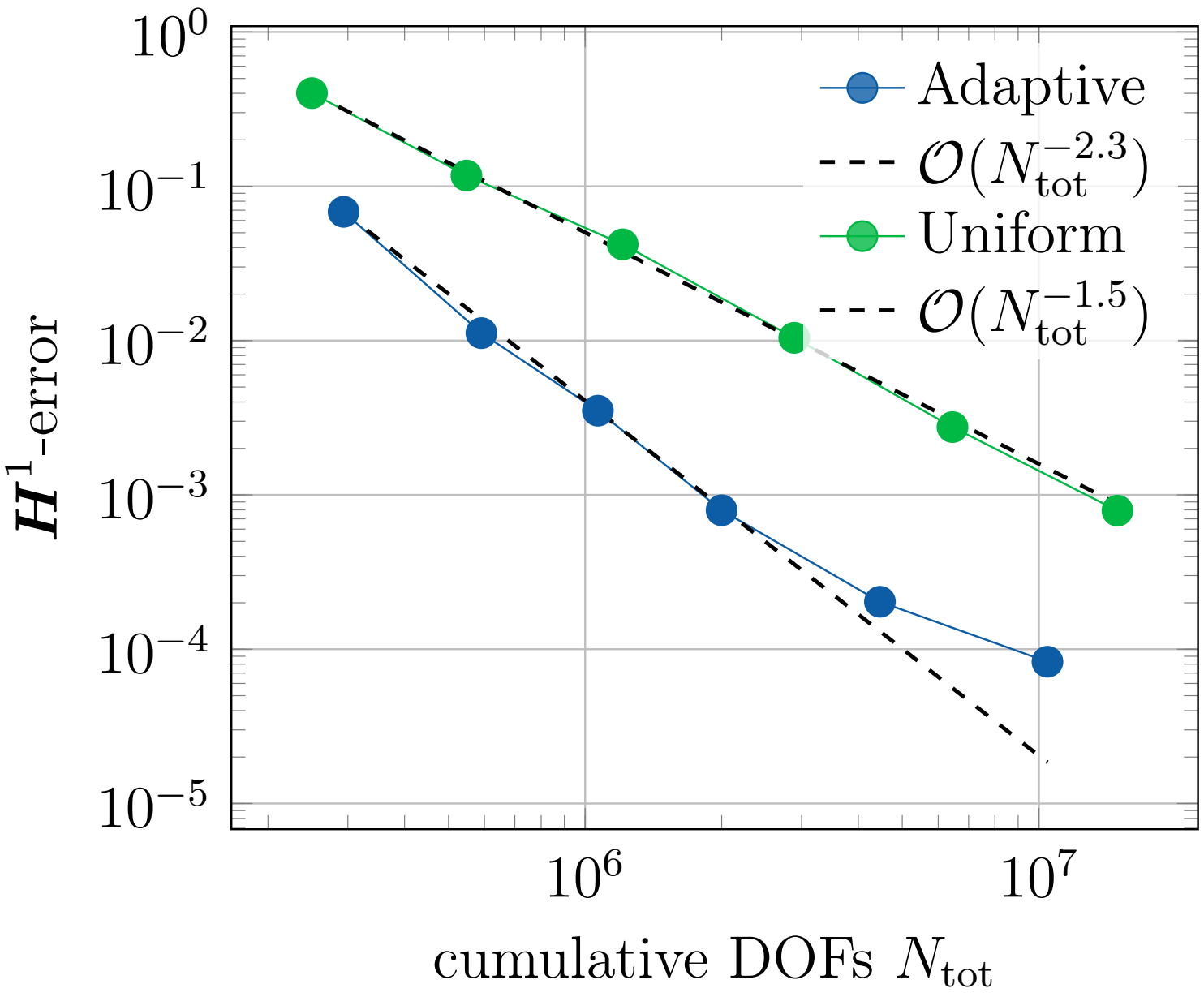
\begin{figure}[htb!]
    \centering
    \resizebox{0.6\textwidth}{!}{%
        \begin{tikzpicture}

\definecolor{darkgray176}{RGB}{176,176,176}
\definecolor{limegreen018569}{RGB}{0,185,69}
\definecolor{teal1293165}{RGB}{12,93,165}

\begin{axis}[
legend cell align={left},
legend style={fill opacity=0.8, draw opacity=1, text opacity=1, draw=none},
log basis x={10},
log basis y={10},
tick pos=both,
xlabel={cumulative DOFs $N_\mathrm{tot}$},
xmajorgrids,
xmode=log,
ylabel={$\bH^1$-error},
ymajorgrids,
ymode=log
]
\addplot [teal1293165, mark=*, mark size=3, mark options={solid}]
table {%
293600 0.0683198
590800 0.0111797
1.06688e+06 0.00351442
1.9992e+06 0.000795294
4.46456e+06 0.000202937
1.04442e+07 8.29251e-05
};
\addlegendentry{Adaptive}
\addplot [thick, black, dashed]
table {%
293600 0.0683198
1.04442e+07 1.84915e-05
};
\addlegendentry{$\OO(N_\mathrm{tot}^{-2.3})$}
\addplot [limegreen018569, mark=*, mark size=3, mark options={solid}]
table {%
250000 0.401682
547600 0.117345
1.21e+06 0.0420669
2.89e+06 0.0104247
6.4516e+06 0.00275113
1.48996e+07 0.000790768
};
\addlegendentry{Uniform}
\addplot [thick, black, dashed]
table {%
250000 0.401682
1.48996e+07 0.000873032
};
\addlegendentry{$\OO(N_\mathrm{tot}^{-1.5})$}
\end{axis}

\end{tikzpicture}
    }
    \caption{
        Example~\ref{EX:bump}:
        Comparison of uniform and adaptive spatial refinement for cubic finite elements w.r.t.\ the cumulative degrees of freedom $N_\mathrm{tot}$.
        The time discretization is based on the uniform \BDF{2} scheme with time step size $\tau = T/100$ and with end time $T = 0.01$.
    }
    \label{FIG:cost-vs-error-bump}
\end{figure}

In this section, we consider the localized bump from \cite[Sct.~3.7]{Banas:2005} propagating through the domain $\Omega=(0,1)^2$.
We set $\alpha=1$, $\ell_{\ex}=1$ and $D=200$.
The exact solution $\bm:[0,T]\times\Omega\to\R^3$ is given by
\begin{align}
   \bm(t,\bx) = \frac{\sqrt{2}}{2}
   \begin{bmatrix}
      0\\
      \sqrt{2-\ee^{-2Dr(t,\bx)}}\\
      \ee^{-Dr(t,\bx)}
   \end{bmatrix},
   \qquad
   r(t,\bx) = (x_1-t-t_0)^2+(x_2-t-t_0)^2,
\end{align}
with $t_0=0.3$.
The external field $\bh_\ext$ is computed such that we obtain the exact solution.
Snapshots of the adapted spatial mesh and the $z$-component of the solution are displayed in Figure~\ref{FIG:mesh-bump}.
Figure~\ref{FIG bump error evolution} compares the performance of uniform and fully adaptive simulations up to $T=0.4$.
For comparable computational cost, the adaptive approach reduces the error by approximately one order of magnitude relative to the uniform simulation.
Furthermore, the global space error estimator provides a reliable estimate of the error throughout the computation.
Figure~\ref{FIG:cost-vs-error-bump} shows the relation between the error and total computational cost for both adaptive and uniform spatial meshes.
The computational cost is measured by
\begin{align*}
    N_\mathrm{tot} = \sum\limits_{n=1}^{N_t} \#\textrm{dofs}(\bV_h^n),
\end{align*}
i.e.,~the cumulative number of degrees of freedom over all time steps.
For uniform refinement, the observed convergence agrees with the expected rate $N_\mathrm{tot}^{-p/d}$ with polynomial degree $p=3$ and space dimension $d=2$.
In contrast, the adaptive strategy exhibits a significantly steeper decay of the error with respect to the computational cost, with an observed convergence rate of approximately $N_\mathrm{tot}^{-2.3}$.

\subsection{A singular example?}\label{EX:Blowup}

The phenomenon of finite time blow-up for the LLG equation has been extensively studied numerically in the literature, especially since no analysis is available for this example.
On the domain $\Omega = (-\frac12, \frac12)^2$ for the smooth initial data
\begin{align}
	\label{EQ: finite time blowup ex}
	\bm_0(\bx) &=
	\begin{cases}
		\frac{1}{A(\bx)^2+|\bx|^2}\bmat{2A(\bx) \bx\\ A(\bx)^2-|\bx|^2}\quad
		& \mbox{if } |\bx| \le 1/2\,,\vspace{4pt}\\
		\bmat{0\\ 0\\ -1} & \mbox{otherwise},
	\end{cases}
\end{align}
where $A(\bx) =(1-2|\bx|)^4/s$ and $s > 0$, the discrete solution on uniform meshes develops a large gradient of the magnetization at the origin and suggests singular behavior of the exact solution.
Increasing $s$ sharpens the concentration of the initial energy density about the origin.
Throughout, we employ $s=16$.

This example was introduced by~\cite{BartelsKoProhl:2008}, where this (discrete) singular behavior was observed on a sequence of uniform meshes.
However, it was already indicated that the (discrete) finite-time blow-up may break down at sufficiently high resolution \cite[Sct.~6.2]{BartelsKoProhl:2008}.
Similar singular dynamics were studied in three spatial dimensions by~\cite{BanasBartelsProhl:2008}, coupling the LLG equation to Maxwell's equations under a non-vanishing external field $\bh_\ext \neq \bzero$.
Further numerical investigations have employed the finite element method~\cite{AldeET:2026}, the finite difference method~\cite{AnGaoSun:2021}, the finite volume method~\cite{GongET:2026}, and the Fourier-spectral method~\cite{ChengShen:2023}.
Notably, all of these works employ uniform spatial meshes.
In \cite{FangWang:2024}, discrete blow-up was reported using an adaptive moving mesh method.
In~\cite{BDFK:2026}, it was already indicated that finite-time blow-up is resolved for an adaptive algorithm at sufficiently high resolution.

In this section, we revisit this problem using the fully adaptive Algorithm~\ref{ALG:Algo1}.
In contrast to the behavior reported in the literature, our computations exhibit a significantly different behavior.
Instead of the discrete blow-up, the magnetization rotates toward the equilibrium state $[0, 0, 1]^\trp$ throughout the domain in the absence of an external field.
We compare the computed solution with a reference solution obtained on a highly refined mesh and observe saturation toward this reference state, using our method with the weak $L^2$ tangent space \eqref{EQ:weak-l2-tp}, but also with the widely used pointwise tangent space that we will introduce later in \eqref{EQ: pw discrete tangent space}.
We further investigate the influence of external fields and observe that a field aligned with $[0, 0, 1]^\trp$ accelerates the rotation toward $[0, 0, 1]^\trp$.
A weak field $\bff$ pointing in the opposite direction delays the rotation, whereas for stronger opposite fields the maximal gradients grows until the computations are terminated.

\begin{figure}[htb!]
  \centering
  \begin{subfigure}[b]{0.31\textwidth}
    \centering
    \includegraphics[width=\textwidth]{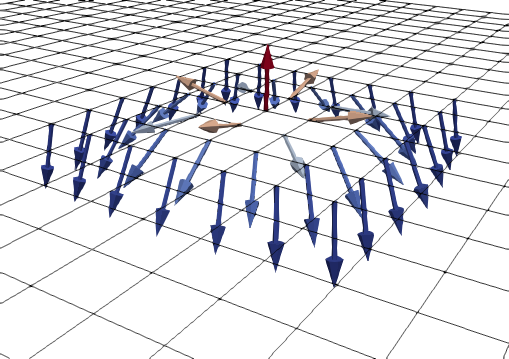}
    \caption{$t = 0$}
  \end{subfigure}
  \hfill
  \begin{subfigure}[b]{0.31\textwidth}
    \centering
    \includegraphics[width=\textwidth]{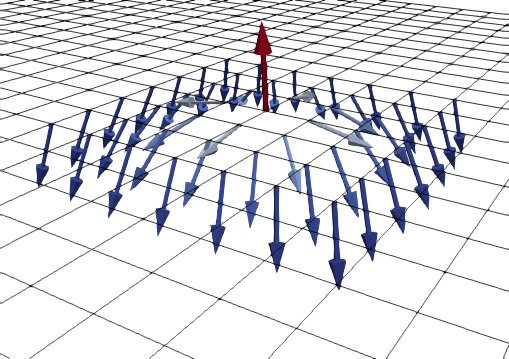}
    \caption{$t \approx 0.0238217$}
  \end{subfigure}
  \hfill
  \begin{subfigure}[b]{0.31\textwidth}
    \centering
    \includegraphics[width=\textwidth]{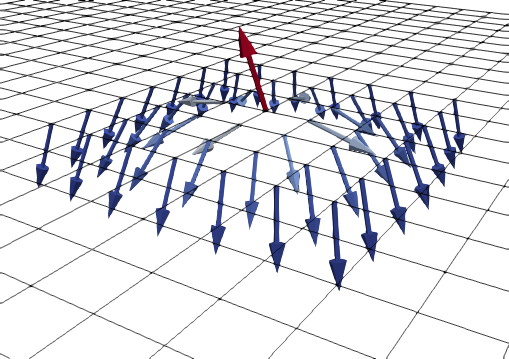}
    \caption{$t \approx 0.0249625$}
  \end{subfigure}

  \vspace{0.5cm}

  \begin{subfigure}[b]{0.31\textwidth}
    \centering
    \includegraphics[width=\textwidth]{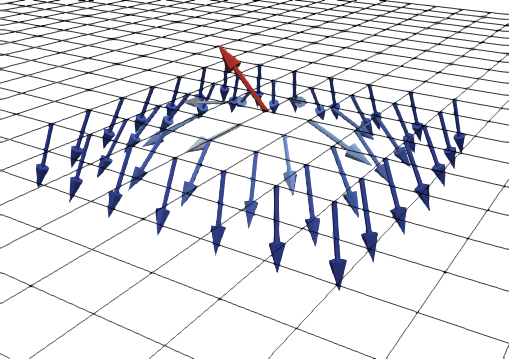}
    \caption{$t \approx 0.0254564$}
  \end{subfigure}
  \hfill
  \begin{subfigure}[b]{0.31\textwidth}
    \centering
    \includegraphics[width=\textwidth]{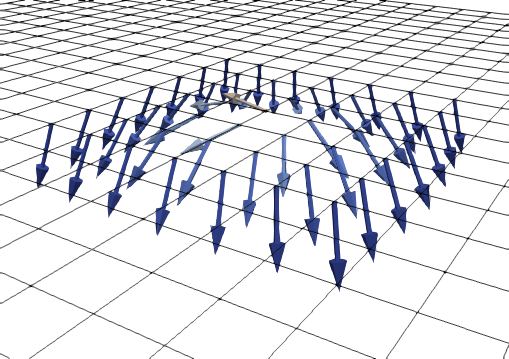}
    \caption{$t \approx 0.0259053$}
  \end{subfigure}
  \hfill
  \begin{subfigure}[b]{0.31\textwidth}
    \centering
    \includegraphics[width=\textwidth]{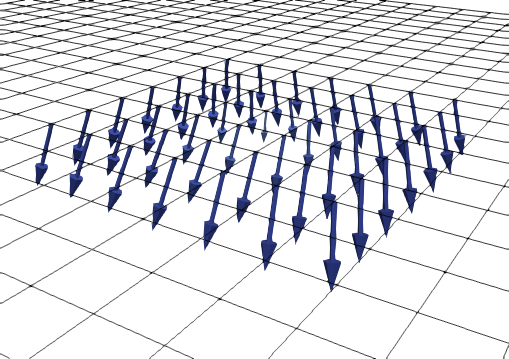}
    \caption{$t = 0.03$}
  \end{subfigure}

  \caption{Example~\ref{EX:Blowup}:
  Nodal values of $\bm_h^n$ for uniform spatial mesh size $h = 1/28$ with $p=1$.
  The color represents the $z$-component of $\bm_h^n$, ranging from $-1$ to $1$.}
  \label{FIG:snapshots_blowup_uni}
\end{figure}

\begin{figure}[htb!]
  \centering
  \begin{subfigure}[b]{0.31\textwidth}
    \centering
    \includegraphics[width=\textwidth]{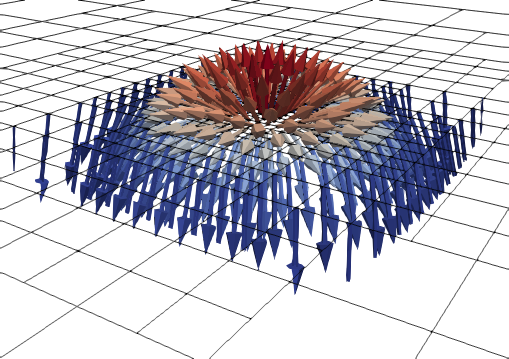}
    \caption{$t = 0$}
  \end{subfigure}
  \hfill
  \begin{subfigure}[b]{0.31\textwidth}
    \centering
    \includegraphics[width=\textwidth]{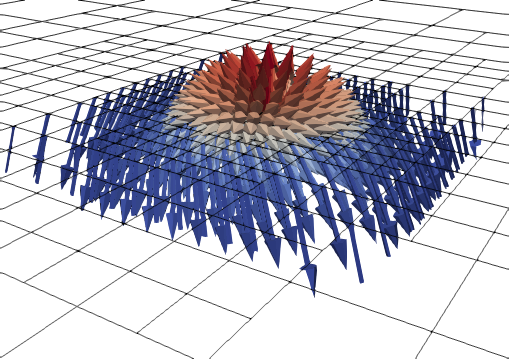}
    \caption{$t \approx 0.7$}
  \end{subfigure}
  \hfill
  \begin{subfigure}[b]{0.31\textwidth}
    \centering
    \includegraphics[width=\textwidth]{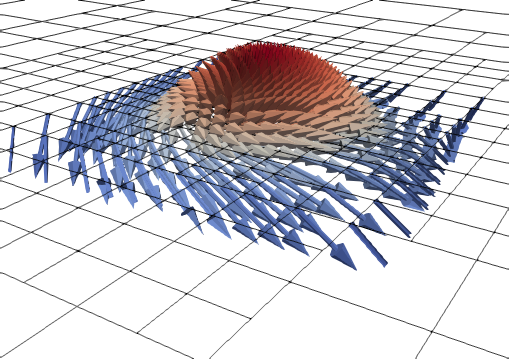}
    \caption{$t \approx 1.4$}
  \end{subfigure}

  \vspace{0.5cm}

  \begin{subfigure}[b]{0.31\textwidth}
    \centering
    \includegraphics[width=\textwidth]{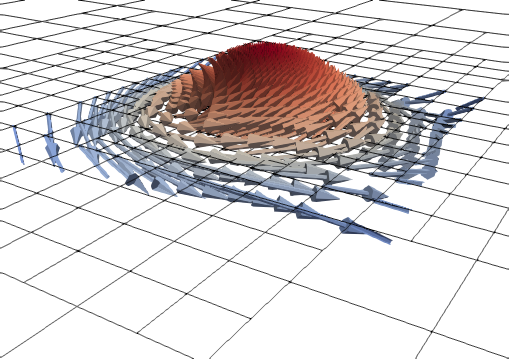}
    \caption{$t \approx 1.7$}
  \end{subfigure}
  \hfill
  \begin{subfigure}[b]{0.31\textwidth}
    \centering
    \includegraphics[width=\textwidth]{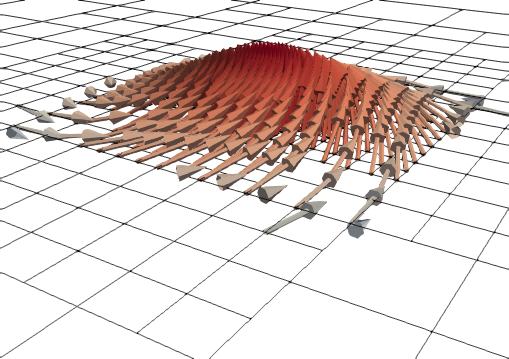}
    \caption{$t \approx 2.0$}
  \end{subfigure}
  \hfill
  \begin{subfigure}[b]{0.31\textwidth}
    \centering
    \includegraphics[width=\textwidth]{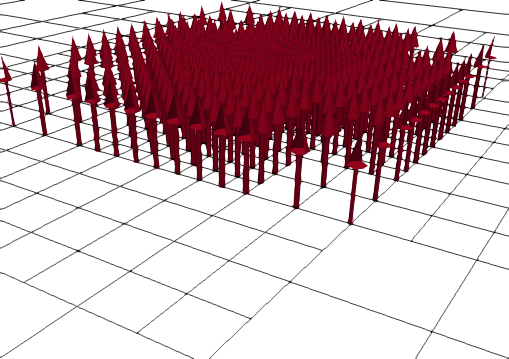}
    \caption{$t = 4.0$}
  \end{subfigure}

  \caption{Example~\ref{EX:Blowup}: Nodal values of $\bm_h^n$ for an adaptive spatial mesh with $\tols = 2 \cdot 10^{-2}$ and $p=3$.
  The color represents the $z$-component of $\bm_h^n$, ranging from $-1$ to $1$.}
  \label{FIG:snapshots_blowup_adapt}
\end{figure}

Figures~\ref{FIG:snapshots_blowup_uni} and \ref{FIG:snapshots_blowup_adapt} present zoomed snapshots of the numerical solutions computed on uniform and adaptive spatial meshes, respectively.
Figure~\ref{FIG:snapshots_blowup_uni} displays the behavior near the discrete blow-up time for a coarse uniform grid, where the magnetization at the center of the domain rapidly changes its orientation.
In contrast, Figure~\ref{FIG:snapshots_blowup_adapt} illustrates the long-term evolution toward the equilibrium state $[0, 0, 1]^\trp$.

\subsubsection{Saturation toward a reference solution}
\begin{figure}[htb!]
    \centering
    \includegraphics[height=6cm,
  keepaspectratio]{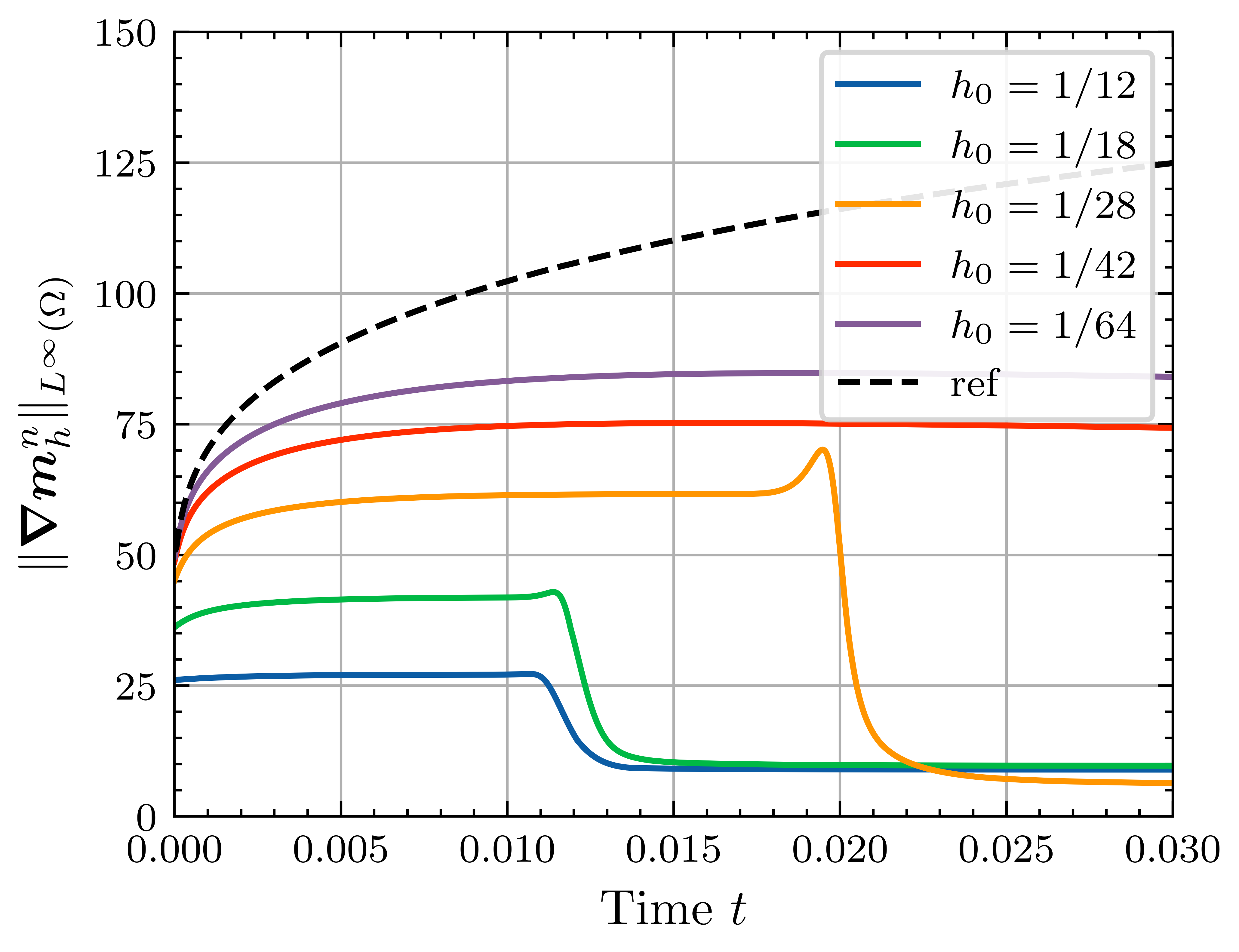}
    \hfill
    \includegraphics[height=6cm,
  keepaspectratio]{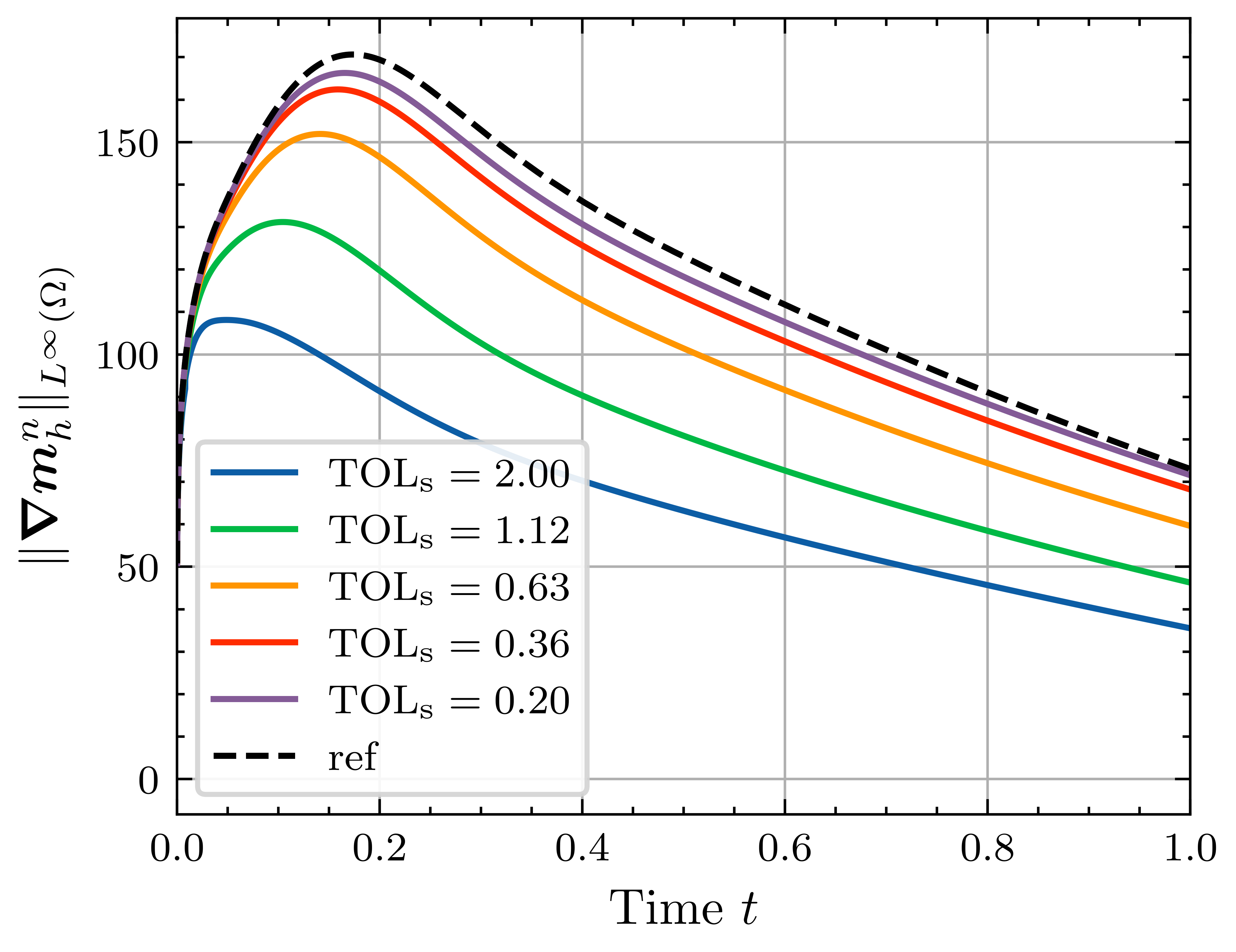}
    \caption{Example~\ref{EX:Blowup}: Evolution of the maximal gradient $\norm{\grad \bm_h^n}_{\bLsym^\infty(\Omega)}$ for uniform (left) and adaptive (right) simulations with linear finite elements without external field.
    The reference solution is computed with the fully adaptive algorithm with cubic finite elements and $\tols = 2\cdot10^{-2}$.
    }
    \label{FIG:blowup-sat}
\end{figure}

We first compare uniform and adaptive spatial discretizations in the absence of an external field.
For time discretization, we employ the \BDFott\ time adaptivity with $\tolt = 10^{-6}$.
Figure~\ref{FIG:blowup-sat} shows the evolution of $\norm{\grad \bm_h^n}_{\bLsym^\infty(\Omega)}$ for a sequence of uniform meshes and for the adaptive algorithm with polynomial degree $p=1$.
On coarse uniform meshes, the maximal gradient exhibits the rapid growth associated with the blow-up behavior reported in the literature.
As the mesh is refined, this behavior is delayed and eventually disappears.
In contrast, the adaptive simulations do not exhibit such a rapid increase in the maximal gradient.
Instead, the computed solutions approach a reference solution obtained with cubic finite elements and a spatial tolerance of $\tols=2\cdot10^{-2}$.
These results indicate that adaptive mesh refinement resolves the strongly localized gradients near the origin.

\begin{figure}[htb!]
    \centering
    \includegraphics[height=6cm,
  keepaspectratio]{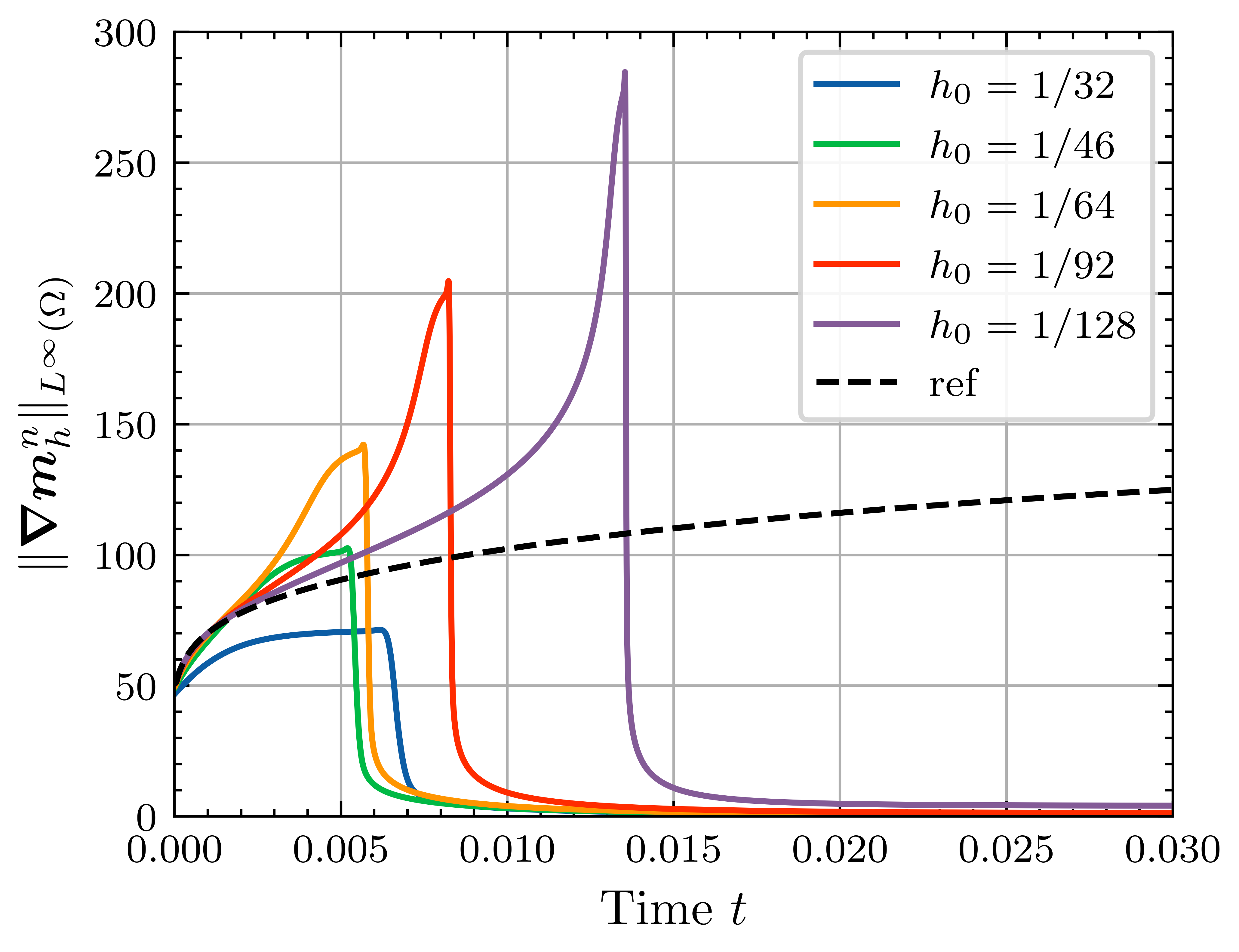}
    \hfill
    \includegraphics[height=6cm,
  keepaspectratio]{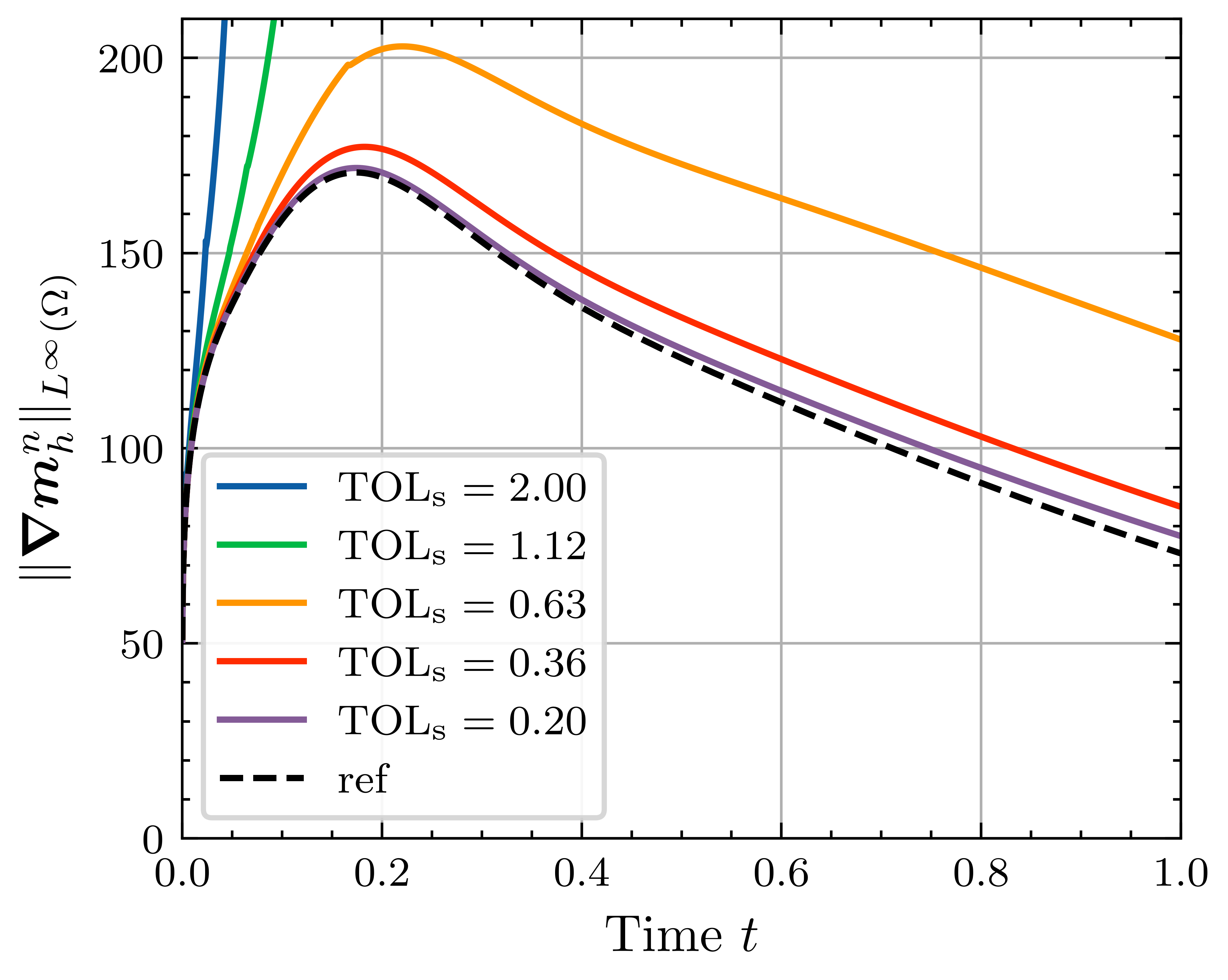}
    \caption{Example~\ref{EX:Blowup}: Evolution of the maximal gradient $\norm{\grad \bm_h^n}_{\bLsym^\infty(\Omega)}$ for uniform (left) and adaptive (right) simulations with linear finite elements with the pointwise TPS \eqref{EQ: pointwise tangent space TPS}.
    The reference solution is computed with the fully adaptive algorithm with cubic finite elements and $\tols = 2\cdot10^{-2}$.
    }
    \label{FIG:blowup-sat-pw}
\end{figure}

\subsubsection{Saturation for the pointwise tangent space}
Next, we consider example \eqref{EQ: finite time blowup ex} with the pointwise TPS, which is used, for instance, in \cite{AlougesJaisson:2006, Alouges:2008, Ruggeri:2016,AkrivisET:2026, BartelsKovacsWang:2024, AldeET:2026}.
We define
\begin{align}
	\label{EQ: pw discrete tangent space}
	\bTsym_{h, \textrm{pw}}^{n}(\bm) \coloneqq \{ \bphi_h^n \in \bV_h^n~:~
    \bm(\bz) \cdot \bphi_h^n(\bz) = 0 \textrm{ for all } \bz \in \NN_h^n\},
\end{align}
where $\NN_h^n$ denotes the set of all nodes in $\TT_h^n$.
Then, the fully discrete scheme is given by: Find $\bm_h^n \in \bV_h^n$ with $\bv_h^{n, (k)} \in \bTsym_{h, \textrm{pw}}^{n}(\hat \bm_h^{n, (k)})$ such that
\begin{align}
	\label{EQ: pointwise tangent space TPS}
	\alpha \dual{\bv_h^{n, (k)}, \bphi_h^n}
      + \dual{\hat \bm_h^{n, (k)} \times \bv_h^{n, (k)}, \bphi_h^n}
      + \ell_{\mathrm{ex}}^2 \dual{\grad \bm_h^n, \grad \bphi_h^n}
    = \dual{\bh_{h, \ext}^n, \bphi_h^n},
\end{align}
for all $\bphi_h^n \in \bTsym_{h, \textrm{pw}}^{n}(\hat \bm_h^{n, (k)})$.
For \eqref{EQ: pointwise tangent space TPS}, we restrict the simulations to linear finite elements, as higher-order convergence is generally not observed for this specific discrete tangent space \cite{Alouges:2008, AlougesET:2014} and employ the same time adaptivity as above with $\tolt = 10^{-6}$.

As illustrated in Figure~\ref{FIG:blowup-sat-pw}, the pointwise TPS exhibits a discrete blow-up for a uniform spatial mesh and large spatial tolerances, whereas the discrete blow-up is avoided when the spatial tolerances are sufficiently small.
The adaptive procedure attempts to mitigate the discrete blow-up by significantly increasing the number of spatial degrees of freedom while simultaneously reducing the time-step size.
We terminate the simulation once the spatial degrees of freedom exceed $2\,000\,000$ or once its time-step size decreased below $1/1000$ of its maximum.
For the two smallest tolerances, the solutions of both TPS formulations \eqref{EQ: discrete LLG} and \eqref{EQ: pointwise tangent space TPS} approach the same reference solution, and no discrete blow-up is observed.

\begin{figure}[htb!]
    \centering
    \includegraphics[width=0.8\textwidth]{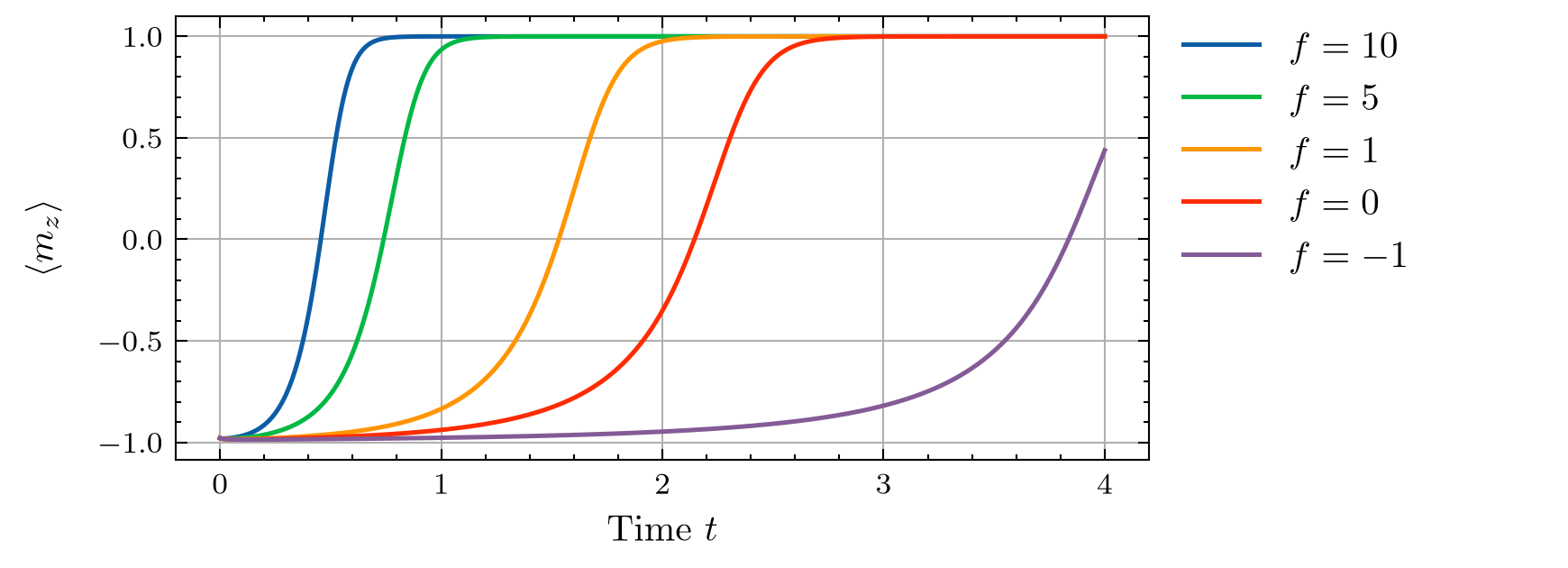}
    \caption{
        Example~\ref{EX:Blowup}:
        Evolution of the average $z$-component $\langle m_z \rangle$ for the fully adaptive algorithm with external field $f \in \{-1, 0, 1, 5, 10\}$.
    }
    \label{FIG:blowup-avg-z}
\end{figure}

\begin{figure}[htb!]
    \centering
    \includegraphics[width=0.8\textwidth]{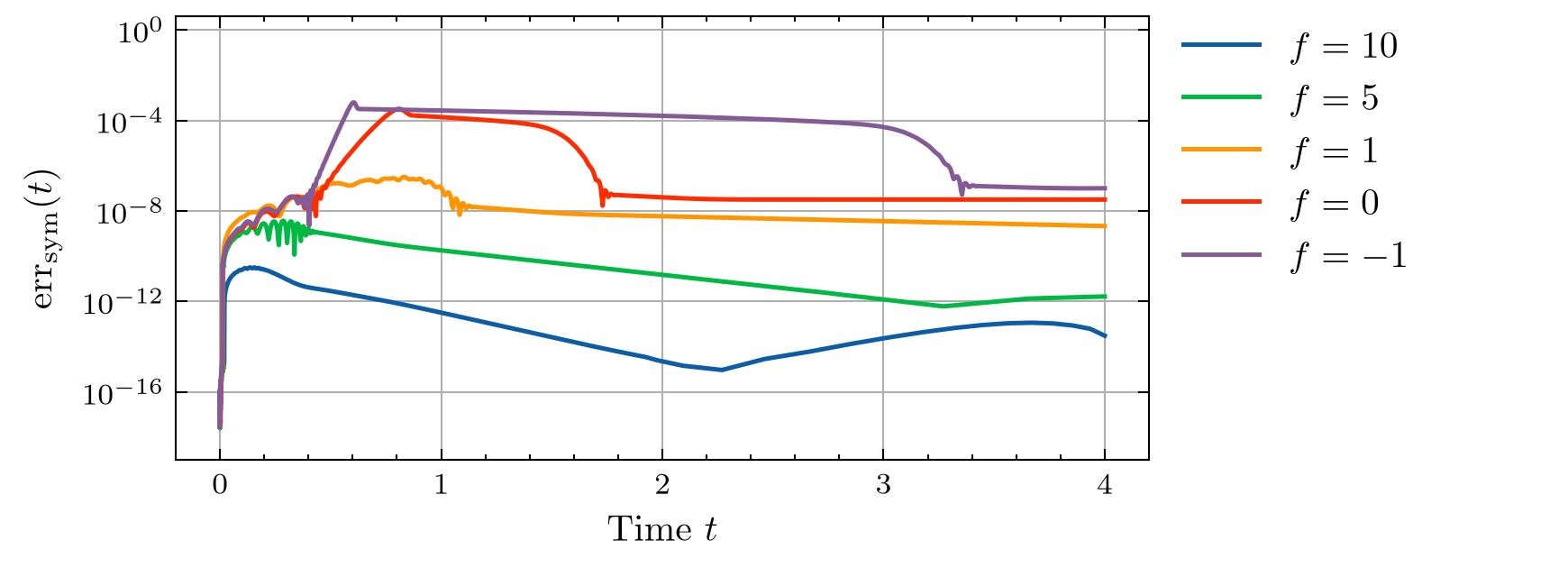}
    \caption{
        Example~\ref{EX:Blowup}:
        Evolution of the symmetry error \eqref{EQ:symm-err} for the fully adaptive algorithm with external field $f \in \{-1, 0, 1, 5, 10\}$.
    }
    \label{FIG:blowup-symm-err}
\end{figure}

\subsubsection{External fields}
We next investigate the influence of an external field $\bh_\ext=[0,0,f]^\trp$ with $f \in [-10, 10]$ using the fully adaptive algorithm with $\tolt = 10^{-6}$, $\tols = 2\cdot10^{-2}$ and cubic finite elements up to the final time $T = 4$.
To monitor the symmetry of the solution, we consider the symmetry error at the center of the domain
\begin{align}
    \label{EQ:symm-err}
    \err_\mathrm{sym}(t) = \sqrt{m_x(t, 0)^2 + m_y(t, 0)^2}.
\end{align}

Figure~\ref{FIG:blowup-avg-z} shows the evolution of the spatially averaged $z$-component of the magnetization.
For positive values of $f$, the magnetization rotates toward the equilibrium state $[0, 0, 1]^\trp$, and the transition occurs earlier as the field strength increases.
More precisely, the average magnetization satisfies $\langle m_z\rangle=0$ at approximately $t\approx0.46$ for $f=10$, at $t\approx0.74$ for $f=5$ and at $t \approx 1.53$ for $f = 1$.
Even in the absence of an external field and for a weak field pointing in the opposite direction, the solution eventually rotates toward $[0, 0, 1]^\trp$ with $\langle m_z\rangle=0$ at $t \approx 2.15$ for $f=0$ and at $t \approx 3.84$ for $f=-1$,~cf.~Figure~\ref{FIG:snapshots_blowup_adapt}.
The corresponding symmetry errors are displayed in Figure~\ref{FIG:blowup-symm-err}.

\begin{figure}[!htbp]
    \centering
    \begin{subfigure}{0.8\textwidth}
        \centering
        \includegraphics[width=\textwidth]{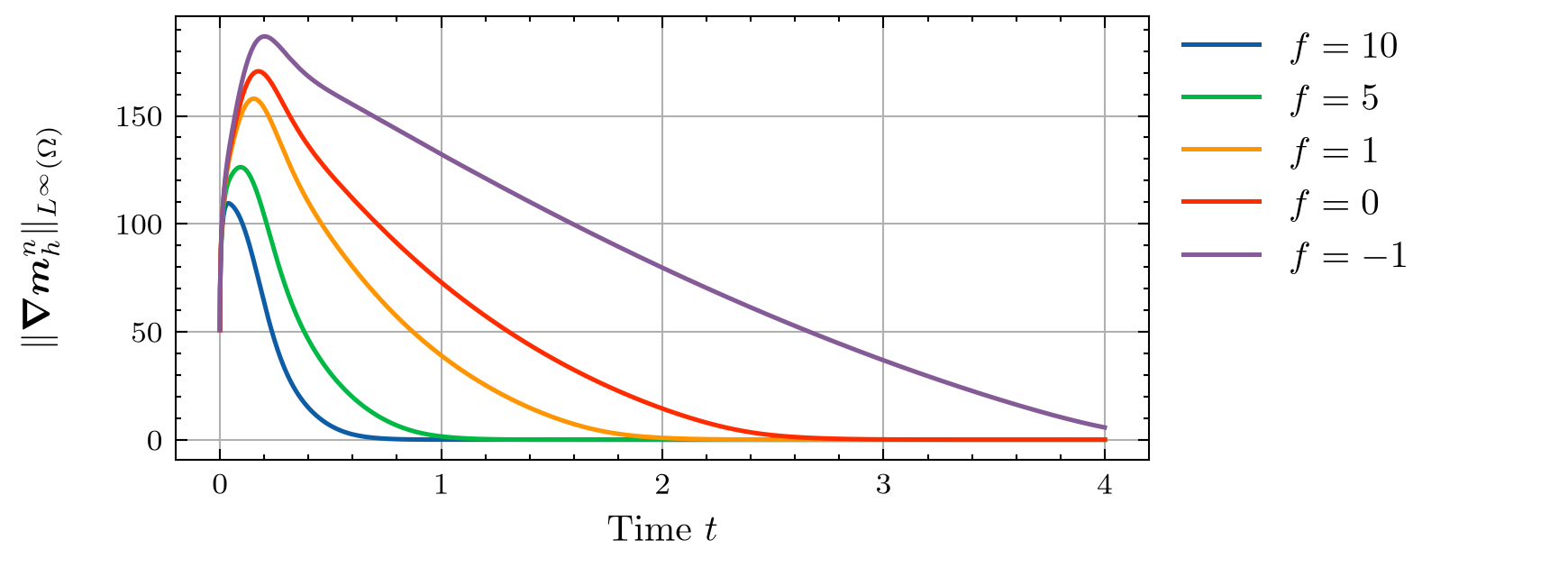}
        \caption{$f\ge-1$}
        \label{FIG:blowup-W1infty-a}
    \end{subfigure}

    \medskip
    \begin{subfigure}{0.8\textwidth}
        \centering
        \includegraphics[width=\textwidth]{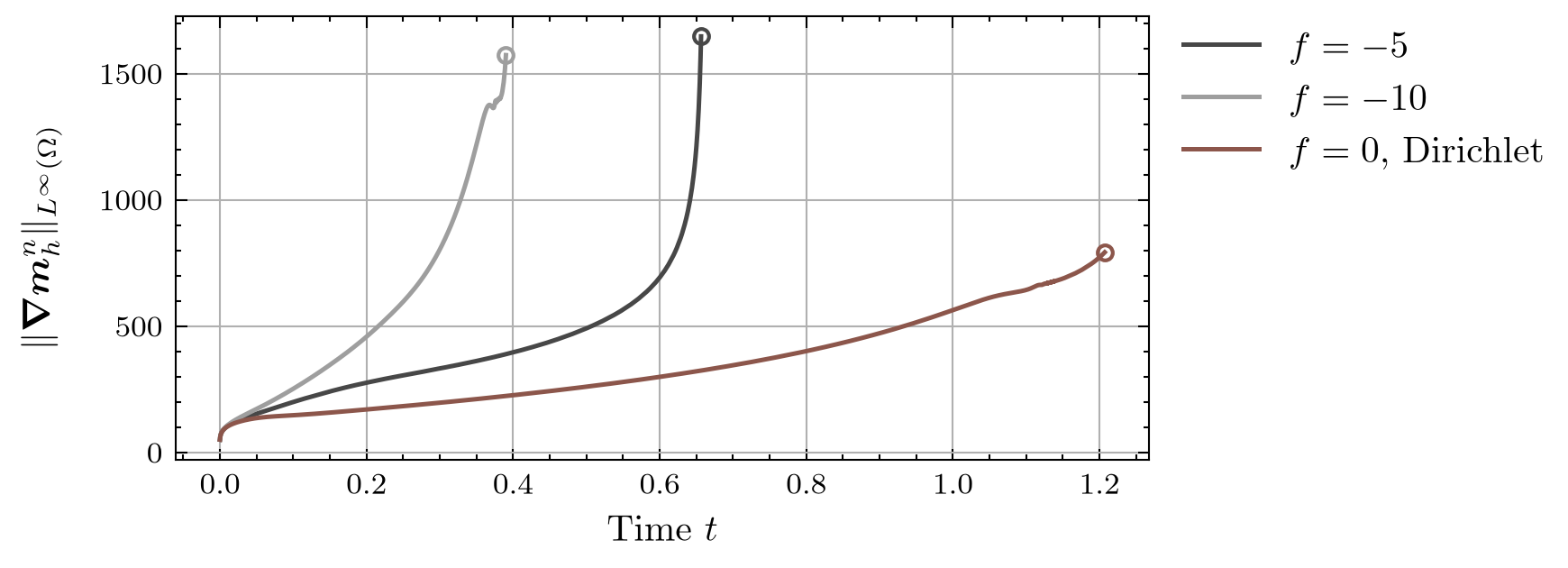}
        \caption{$f\le-5$ and Dirichlet data}
        \label{FIG:blowup-W1infty-b}
    \end{subfigure}
    \caption{
        Example~\ref{EX:Blowup}:
        Evolution of the maximal gradient $\norm{\grad \bm_h^n}_{\bLsym^\infty(\Omega)}$ for the fully adaptive algorithm with external field $f \in \{-10, -5, -1, 0, 1, 5, 10\}$ and for Dirichlet data $[0,0,-1]^\trp$ with $f=0$, up to $T=4$.
        Circles mark computations that are terminated before $T$.
    }
    \label{FIG:blowup-W1infty}
\end{figure}

\begin{figure}[!htbp]
    \centering
    \includegraphics[width=\textwidth]{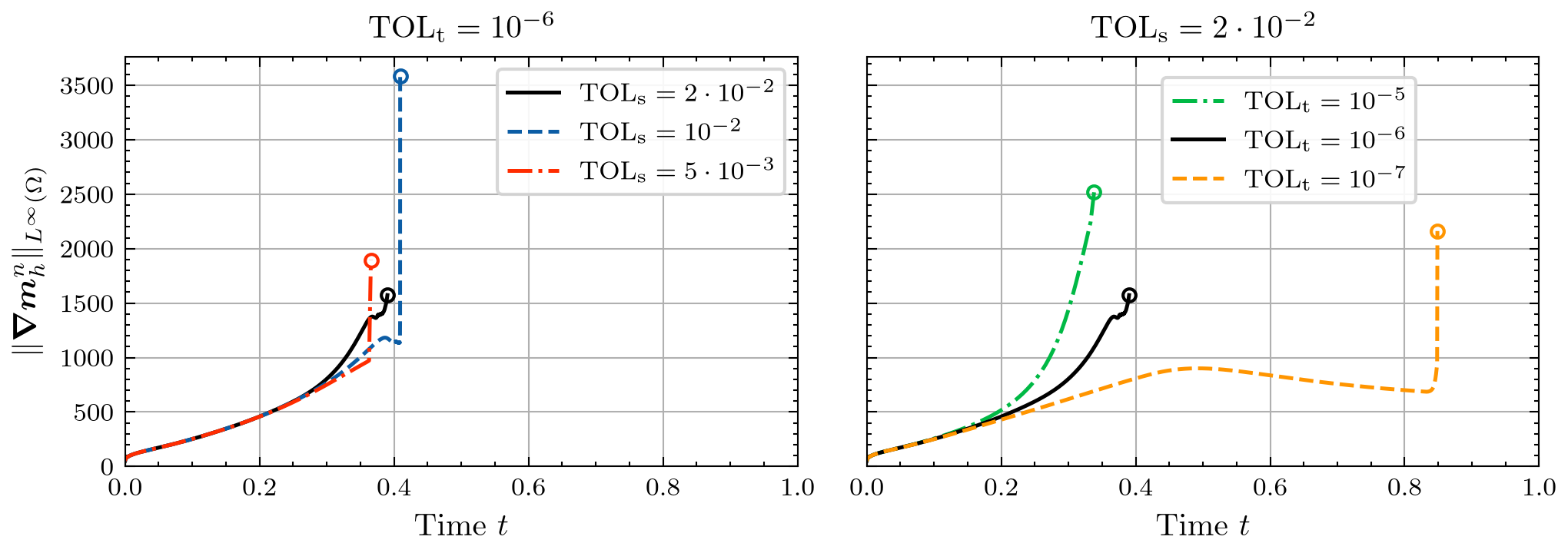}
    \caption{Example~\ref{EX:Blowup}, $f=-10$: Maximal gradient for different spatial tolerances with $\tolt=10^{-6}$ (left) and for different time tolerances with $\tols=2\cdot10^{-2}$ (right).
    The solid curves are taken from Figure~\ref{FIG:blowup-W1infty-b}.
    Circles mark computations that are terminated before $T$.
    }
    \label{FIG:blowup-tolerances}
\end{figure}

Finally, Figure~\ref{FIG:blowup-W1infty} depicts the evolution of the maximal gradient for $f\in \{-10,-5,-1,0,1,5,$ $10\}$.
For $f \ge -1$, the maximal gradient $\norm{\grad \bm_h^n}_{\bLsym^\infty(\Omega)}$ remains bounded up to the final time $T$.
For $f=-5$ and $f=-10$, the gradient increases until the computations are terminated at $t\approx0.66$ and $t \approx 0.39$, respectively,~cf.~Figure~\ref{FIG:blowup-W1infty-b}.
In Figure~\ref{FIG:blowup-tolerances}, further computations for $f=-10$ with other tolerances show that the computation ends early in each case.

\begin{Remark}[Dirichlet boundary data]
    We also apply the adaptive algorithm to the initial data \eqref{EQ: finite time blowup ex} with $f=0$ subject to Dirichlet boundary conditions $[0, 0, -1]^\trp$ on $\ptl \Omega$.
    Similarly to the case $f\le -5$, the maximal gradient increases until the computation is terminated at $t \approx 1.2$,~cf.~Figure~\ref{FIG:blowup-W1infty-b}.
\end{Remark}

\section{Conclusion}
We presented a reliable, fully adaptive tangent-plane finite element scheme for the Landau--Lifshitz--Gilbert equation
and some numerical examples that demonstrate the effectiveness of the approach.
For the time-error part we show that it fits well to the local truncation error usually used for variable time-stepping for BDF-methods.
In case of an example for which discrete finite-time blow-up of the magnetization gradient has repeatedly been reported, our fully adaptive simulations prevent such singularities from forming.
Instead, the gradient remains bounded and the solution relaxes smoothly toward a stable equilibrium.
These results suggest that the previously reported discrete blow-up reflects an artifact of insufficient (spatial) resolution rather than a genuine singularity of the continuous solution.

\subsection*{Acknowledgement}
Willy Dörfler and Stefan Karch gratefully acknowledge the support of the Deutsche Forschungsgemeinschaft (DFG, German Research Foundation) within the SFB 1173 'Wave Phenomena' (Project ID 258734477).
Stefan Karch additionally acknowledges the support of the ERC grant
OPTIMAL (grant agreement No. 101125225).

\printbibliography
\end{document}